\documentclass[10pt]{amsart}
\usepackage{amsfonts}
\usepackage{amsmath}
\usepackage{amssymb}
\usepackage[margin=1.2in]{geometry}
\usepackage{verbatim}
\usepackage{xcolor}
\usepackage{bm}
\usepackage[shortlabels]{enumitem}
\usepackage{comment}

\usepackage{graphicx}
\usepackage{float}
\usepackage{caption}
\usepackage{booktabs}
\usepackage{array}

\makeatletter
\@namedef{subjclassname@2020}{%
  \textup{2020} Mathematics Subject Classification}
\makeatother

\usepackage[sort,space]{cite}

\usepackage[colorlinks=true,linkcolor=black,citecolor=green!35!black,urlcolor=blue!55!black]{hyperref}
\hypersetup{linktoc=page}
\usepackage[nameinlink]{cleveref}
\usepackage{placeins}

\usepackage{aliascnt}
\newtheorem{theorem}{Theorem}[section]
\newcommand{\newsharedtheorem}[2]{%
  \newaliascnt{#1}{theorem}\newtheorem{#1}[#1]{#2}\aliascntresetthe{#1}}
\newsharedtheorem{corollary}{Corollary}
\newsharedtheorem{lemma}{Lemma}
\newsharedtheorem{definition}{Definition}
\theoremstyle{remark}
\newsharedtheorem{remark}{Remark}
\theoremstyle{definition}
\newsharedtheorem{assumption}{Assumption}
\newsharedtheorem{example}{Example}
\crefname{assumption}{assumption}{assumptions}
\usepackage{etoolbox}

\AtBeginEnvironment{example}{\pushQED{\qed}}
\AtEndEnvironment{example}{\popQED}
\AtBeginEnvironment{remark}{\pushQED{\qed}}
\AtEndEnvironment{remark}{\popQED}

\def\L{\mathcal{L}}

\def\e{\mathrm{e}}

\newcommand {\oo}[1]{{\mbox{\em o}}\left(#1\right)}
\newcommand {\OO}[1]{{\mathcal O}\left(#1\right)}

\newcommand{\RR}{{\mathbb R}}

\newcommand {\Rd} {\RR^{d}}

\renewcommand{\vector}[1]{\boldsymbol{#1}}
\newcommand{\matrixx}[1]{\mathbf{#1}}
\newcommand {\X}{{\vector{x}}}
\newcommand{\vct}[1]{\boldsymbol{#1}}

\newcommand {\I}{[0,T]}

\newcommand {\vphi } {\varphi }

\newcommand {\domain}{\Omega}
\newcommand {\normal}{\vct{\nu}}

\newcommand {\meas}[1] {\left|#1\right|}

\newcommand {\pdt}{\partial_t}

\DeclareMathOperator{\Leb}{L}

\DeclareMathOperator{\Cont}{C}

\DeclareMathOperator{\Hi}{H}
\DeclareMathOperator{\Wi}{W}
\DeclareMathOperator{\di}{d\hspace{-1.5pt}}
\DeclareMathOperator{\didiff}{d}

\newcommand{\dd}{\,\mathrm{d}}

\newcommand {\dt}{ \di t}
\newcommand {\ds}{\dd s}
\newcommand {\dr}{ \di r}
\newcommand {\dX}{ \di \X}

\newcommand {\diver } {\nabla \cdot }
\newcommand{\spanset}{\operatorname{span}}

\newcommand {\scalk}[3]{\left(#1,#2\right)_{#3}}
\newcommand{\abs}[1]{\left\lvert #1 \right\rvert}

\newcommand {\imbed} {\hookrightarrow}

\newcommand {\lp}[1]{\Leb^{#1} (\domain )}
\newcommand {\lpb}[1]{\Leb^{#1} (\partial\domain )}
\newcommand {\hk}[1]{\Hi^{#1}(\domain )}

\newcommand {\lpkIX}[2]{\Leb^{#1}\left(0,T;#2\right)}
\newcommand {\cIX}[1]{\Cont\left(\I;#1\right)}

\newcommand{\R}{\mathbb{R}}

\newcommand{\nrm}[1]{\lVert #1\rVert}
\newcommand{\nV}[1]{\lVert #1\rVert_{V}}
\newcommand{\nS}[1]{\lVert #1\rVert_{V^*}}
\newcommand{\dual}[2]{\langle #1,#2\rangle}
\newcommand{\ip}[2]{(#1,#2)}
\newcommand{\eps}{\varepsilon}

\newcommand{\Dcap}{\pdt^{\beta}}
\newcommand{\fbar}{\overline{f}}
\newcommand{\Pf}{P_f}
\newcommand{\Amat}{\matrixx{A}}
\newcommand{\Fn}{\mathcal{F}}
\newcommand{\Gn}{\mathcal{G}}
\newcommand{\Jop}{\mathcal{J}}
\newcommand{\Nop}{\mathcal{N}}
\newcommand{\Theop}{\Theta}
\newcommand{\gfun}{\mathfrak{g}}
\newcommand{\Eop}{\mathcal{E}}
\newcommand{\Kop}{\mathcal{K}}
\newcommand{\Sop}{\mathcal{S}}

\newcommand{\DA}[1]{D(A^{#1})}

\begin{document}

\title[Source reconstruction in nonlinear subdiffusion]{Reconstruction of a time-dependent source in nonlinear subdiffusion from an integral measurement: well-posedness and behaviour near $t=0$}

\author[N.~Koshkarbayev]{Nurbol Koshkarbayev$^{1,2}$}
\address[1]{Institute of Mathematics and Mathematical Modeling\\
Pushkina 125\\
Almaty\\
Kazakhstan}

\author[K.~Van~Bockstal]{Karel Van Bockstal$^{2}$}
\address[2]{Ghent Analysis \& PDE Center, Department of Mathematics: Analysis, Logic and Discrete Mathematics\\ Ghent University\\ Krijgslaan 297\\ B 9000 Ghent\\ Belgium}
\email{nurbol.koshkarbayev@UGent.be,karel.vanbockstal@UGent.be}


\begin{abstract}
We consider the recovery of the time-dependent amplitude $h(t)$ of the source $h(t)f(\X)$ in the nonlinear subdiffusion equation $\pdt^\beta u-\diver(\Amat\nabla u)+cu=h(t)f(\X)+F(t,\X,u)+\int_0^tG(s,\X,u(s,\X))\ds$, $0<\beta<1$, with an inhomogeneous Neumann condition, from the measurement $\int_\domain u\dX=m(t)$. We first prove existence, uniqueness and Lipschitz stability of mild solutions, and their equivalence with weak solutions, for $u_0\in\lp{2}$, without compatibility assumptions at this level and with a possibly nonzero initial Caputo derivative $\mu_0=\pdt^\beta m(0)$ of the measurement. If the initial value is compatible with the flux at the boundary, the state has the initial layer $u(t)=u_0+t^\beta\mathfrak G_0/\Gamma(1+\beta)+o(t^\beta)$, where $\mathfrak G_0$ is the defect of the equation at $t=0$, whose integral over $\domain$ is $\mu_0$.  If $F$ depends on $u$, the expansion of the source contains an additional $t^\beta$ contribution with an explicit coefficient. As a consequence, schemes that compute $h$ from a discrete Caputo derivative of $m$, such as the L1 formula and the convolution quadrature, have an error at the first time level that tends to an explicit nonzero multiple of $\mu_0$ as the first time step tends to zero, on uniform and on graded meshes.
\end{abstract}

\maketitle

\section{Introduction}
\label{sec:intro}

Let $\domain\subset\Rd$ be a bounded domain with Lipschitz boundary $\partial\domain$ and outward unit normal $\normal$, let $T>0$, $\beta\in(0,1)$ and $c\ge0$. We consider the inverse problem of finding a pair $\{u,h\}$ such that
\begin{equation}\label{eq:pde}
\begin{cases}
\Dcap u-\diver(\Amat\nabla u)+cu=h(t)f(\X)+F(t,\X,u)+\int_0^t\!G(s,\X,u(s,\X))\ds &\text{in }(0,T]\times\domain,\\
-\Amat\nabla u\cdot\normal=g&\text{on }(0,T]\times\partial\domain,\\
u(0,\cdot)=u_0&\text{in }\domain,
\end{cases}
\end{equation}
and
\begin{equation}\label{eq:measurement}
\int_\domain u(t,\X)\dX=m(t),\qquad t\in\I.
\end{equation}
Here $\Dcap$ denotes the Caputo derivative of order $\beta$,
\begin{equation}\label{eq:caputo}
\Dcap u:=\pdt\big[g_{1-\beta}*(u-u_0)\big],\qquad (k*w)(t):=\int_0^tk(t-s)w(s)\ds,\qquad g_\gamma(t):=\frac{t^{\gamma-1}}{\Gamma(\gamma)} .
\end{equation}
The diffusion matrix $\Amat=\Amat(\X)$, the reaction coefficient $c$, the source profile $f$, the flux $g$, the initial value $u_0$, the measurement $m$ and the nonlinearities $F$ and $G$ are given, and the amplitude $h$ of the source is unknown. The integral term is a Volterra term whose integrand depends on the integration variable $s$; kernels that depend on $t-s$ are not considered. Such problems arise when the total amount of a substance (or of absorbed energy) is monitored while the strength of a source with a known spatial distribution is unknown, e.g.\ for microwave heating \cite{IC16,HV22}.

Inverse source problems with an integral overdetermination are classical for parabolic equations \cite{CEvdH87,POV00,CL88,GS15} and have been studied for several related evolution equations \cite{VBS17,VBM22,GMVB20,VBK26,VBKA26,AR26}. For time-fractional equations, see the overviews \cite{JR15,LLY19}; sources and coefficients have been recovered from final-time data, from point, boundary and integral measurements and from more general functionals of the solution, see e.g.\ \cite{SY11b,WZW13,WW14,YMH17,SSV19,VB21b,WZ13,GW19,IC16,AS23,SRT25a,LSZW19,HV22b,ZL19,JSZ24,SRT25b}.

Integrating \eqref{eq:pde} over $\domain$ and using \eqref{eq:measurement} expresses $h$ in terms of $u$ and the data, see \eqref{eq:h-formula}; this elimination uses the Neumann condition and is the starting point of \cite{SS16,HV22,HV22b}. In \cite{SS16}, the elliptic part has time-dependent diffusion, convection and reaction coefficients, and the nonlinearity appears under a time integral, i.e.\ $F=0$ in \eqref{eq:pde}. A weak solution is constructed by Rothe's method for $u_0\in\hk{1}$ and $m\in\Cont^2\I$ under the compatibility condition that the equation holds at $t=0$, and uniqueness is proved for $m\in\Cont^1\I$ in a class with $\pdt u\in\Leb^2(0,T;\lp{2})$. Both conditions on $m$ imply $\Dcap m(0)=0$, and without compatibility, $\nrm{\pdt u(t)}_{\lp{2}}$ behaves like $t^{\beta-1}$, which is not square integrable for $\beta\le\frac12$. Such non-smooth solutions are admitted in \cite{HV22}, again for time-dependent coefficients and $F=0$. On uniform meshes, existence is proved for $u_0\in\hk{1}$ and $\Dcap m(0)=0$, and uniqueness for a nonlinearity that is linear in $u$; on graded meshes, existence and uniqueness are proved for Lipschitz nonlinearities and $u_0\in\lp{2}$, also if $\Dcap m(0)\ne0$, under the assumption that the solution satisfies $\abs{\pdt^lu(t,\X)}\le C(1+t^{\beta-l})$, $l=0,1,2$; see \cite{HV22b} for the multi-term case. In both papers, the reaction coefficient depends only on $t$ and the nonlinearity appears under a time integral, which is used in the uniqueness proofs, cf.\ \cite[Sect.~2]{HV22}.

The experiments of \cite{HV22} reveal a second difficulty. In three of the four test problems, the Caputo derivative of $m$ does not vanish at $t=0$, and the source reconstructed on a uniform mesh deviates from the exact one near $t=0$; on graded meshes, the deviation is confined to a shorter interval. Refining the mesh does not remove this first-node error. The source is computed from a discrete Caputo derivative of $m$, and if $m(t)-m(0)$ behaves like $\mu_0t^\beta/\Gamma(1+\beta)$ with $\mu_0\ne0$, the relative error of this derivative at the first node $t_1$ does not depend on $t_1$. Hence, the error of the source at $t_1$ tends to a nonzero constant as $t_1\to0$, on any family of meshes. For the state, in stable schemes such as the L1 schemes analysed in \cite{SOG17,LLZ18}, this truncation error is damped; the source, however, is obtained from the discrete derivative itself. Since $m(t)-m(0)$ is the integral of $u(t)-u_0$ over $\domain$, this behaviour of the measurement reflects the initial layer of the state, by which we mean the leading non-smooth term of $u(t)$ near $t=0$. If $u_0$ is compatible with the boundary flux, this term has the form $t^\beta v$ with $v$ independent of $t$, i.e.\ $u(t)=u_0+t^\beta v+\oo{t^\beta}$, and its integral over $\domain$ is $\mu_0t^\beta/\Gamma(1+\beta)$, see \Cref{thm:regularity}. Hence, if $\mu_0\ne0$, then $u^{\prime}(t)$ is unbounded as $t\searrow0$; such layers are typical for time-fractional equations~\cite{SY11,McL10,St16}.

In this paper, we study \eqref{eq:pde}--\eqref{eq:measurement} with a time-independent elliptic part; for time-independent coefficients, the problem of \cite{HV22} is the special case $F=0$. Our main message is that a nonzero initial Caputo derivative $\mu_0=\Dcap m(0)$ of the measurement generates an initial layer of the state, whose direct discrete differentiation produces an error of the reconstructed source at the first time level whose limit as $t_1\to0$ does not depend on the mesh. Our contributions are the following.
\begin{enumerate}[label=(\roman*), leftmargin=*, topsep=0pt]
\item \emph{Well-posedness} (\Cref{sec:wellposed}). After the elimination of $h$, the state solves a direct problem with a nonlocal nonlinearity, which we reformulate using a projection. For $u_0\in\lp{2}$, $g\in\cIX{\lpb{2}}$ and $m=m(0)+I_t^\beta\mu$ with $\mu\in\Cont\I$, this problem has a unique mild solution, which depends Lipschitz continuously on the data and coincides with the weak solution (\Cref{thm:wellposed,thm:weak-mild}). The proof is a contraction argument; the point is the generality of the setting: neither compatibility conditions nor assumptions on the regularity of the solution are needed, $\Dcap m(0)$ may be nonzero, $F$ may depend on $u$, and no time integral in front of the nonlinearity is required.
\item \emph{Initial layer} (\Cref{sec:layer}). We subtract from $u$ the exact response to the boundary flux, also for fluxes with a power-type singularity in time as in \cite{HV22}. If $u_0$ is compatible with the flux at the boundary, then $\nrm{u(t)-u_0}_{\lp{2}}\le Ct^\beta$, $\nrm{u^{\prime}(t)}_{\lp{2}}\le Ct^{\beta-1}$ and $u(t)=u_0+t^\beta\mathfrak G_0/\Gamma(1+\beta)+\oo{t^\beta}$, where $\mathfrak G_0$ is the defect of the equation at $t=0$, whose integral over $\domain$ is $\Dcap m(0)$ (\Cref{thm:regularity}). If $F$ depends on $u$, the source contains an additional $t^\beta$ contribution with an explicit coefficient (\Cref{cor:source-layer}).
\item \emph{The source at the first time level} (\Cref{sec:first-node}). For schemes that compute $h$ from a discrete Caputo derivative of $m$, such as the L1 formula on any mesh and the convolution quadrature used in \cite{HV22}, the error of the source at $t_1$ tends to an explicit nonzero constant if $\Dcap m(0)\ne0$ (\Cref{thm:first-node}).
\end{enumerate}
\Cref{tab:comparison} compares the assumptions and results with those of \cite{SS16,HV22}. 
Time-dependent coefficients, which are admitted in \cite{SS16,HV22}, are not covered here, since we use the solution operators of a time-independent elliptic operator. Technical proofs are given in the appendices.

\begin{table}[htbp]
\centering\footnotesize
\caption{Assumptions and results of \cite{SS16}, \cite{HV22} and this paper; all three consider an integral measurement and a Neumann condition.}\label{tab:comparison}
\renewcommand{\arraystretch}{1.15}
\begin{tabular}{@{}>{\raggedright}p{0.15\linewidth}>{\raggedright}p{0.235\linewidth}>{\raggedright}p{0.27\linewidth}>{\raggedright\arraybackslash}p{0.26\linewidth}@{}}
\toprule
 & \cite{SS16} & \cite{HV22} & this paper\\
\midrule
elliptic part & $\Amat(t,\X)$, convection, $c(t)\ge0$ & $\Amat(t,\X)$, $c(t)\ge c_0>0$ & $\Amat(\X)$, constant $c\ge0$\\
nonlinearity & $\int_0^tF(s,\X,u)\ds$ & $\int_0^tF(s,\X,u)\ds$ & $F(t,\X,u)+\int_0^tG(s,\X,u)\ds$\\
existence & $u_0\in\hk{1}$, $m\in\Cont^2\I$, equation holds at $t=0$ & uniform mesh: $u_0\in\hk{1}$, $\Dcap m(0)=0$; graded mesh: bounds on $\pdt^lu$, $l\le2$, assumed & $u_0\in\lp{2}$, $\Dcap m\in\Cont\I$\\
uniqueness & $m\in\Cont^1\I$, $\pdt u\in\Leb^2(0,T;\lp{2})$ & uniform mesh: $F$ linear in $u$; graded mesh: bounds on $\pdt^lu$, $l\le2$, assumed & unique mild solution, equal to the weak solution; Lipschitz stability\\
$\Dcap m(0)\ne0$ & excluded & graded mesh, under the assumed bounds & admitted\\
behaviour at $t=0$ & compatible data & bounds on $\pdt^lu$ assumed & initial layer with $\mathfrak G_0$; bounds on $u^{\prime}$ and $h^{\prime}$; $t^\beta$ term in $h$\\
first time level & --- & --- & limit of the source error\\
\bottomrule
\end{tabular}
\end{table}

The remainder of the paper is organised as follows. \Cref{sec:setting} introduces the functional setting and solution concepts. \Cref{sec:wellposed} eliminates the unknown source and establishes well-posedness and weak--mild equivalence. \Cref{sec:layer} derives the initial-layer expansions, and \Cref{sec:first-node} identifies the resulting first-node obstruction. The conclusions are given in \Cref{sec:conclusions}, while auxiliary operator results and technical proofs are collected in  Appendices~\ref{app:operators} and~\ref{app:further}.

\section{Setting and preliminaries}
\label{sec:setting}

\subsection{Notation and assumptions}\label{subsec:assumptions}

Throughout, $H:=\lp{2}$ and $V:=\hk{1}$, so that $V\imbed H\imbed V^*$. We denote by $\ip{\cdot}{\cdot}$ and $\nrm{\cdot}$ the inner product and the norm in $H$, by $\nV{\cdot}$ and $\nS{\cdot}$ the norms in $V$ and $V^*$, by $\dual{\cdot}{\cdot}$ the duality pairing between $V^*$ and $V$, and by $\scalk{\cdot}{\cdot}{\partial\domain}$ the inner product in $\lpb{2}$; $1$ denotes the constant function with value one on $\domain$ or on $\partial\domain$. For Banach spaces $X$ and $Y$, $\L(X,Y)$ denotes the space of bounded linear operators from $X$ to $Y$, and $\L(X):=\L(X,X)$. For $\gamma>0$, $g_\gamma$ is defined in \eqref{eq:caputo} and 
\[I_t^\gamma w:=g_\gamma*w.\]
Recall that $g_\gamma*g_\delta=g_{\gamma+\delta}$, so that $I_t^\gamma I_t^\delta=I_t^{\gamma+\delta}$, and that
\begin{equation}\label{eq:powers}
I_t^\gamma\big(s^a\big)(t)=\frac{\Gamma(a+1)}{\Gamma(a+\gamma+1)}\,t^{a+\gamma}\quad(a>-1),\qquad
\Dcap\big(t^{a+\beta}\big)=\frac{\Gamma(a+\beta+1)}{\Gamma(a+1)}\,t^{a}\quad(a>-\beta).
\end{equation}
By $C$ we denote a generic positive constant that may depend on the data and on $T$, but not on $t$.

\begin{assumption}\label{ass:data}
\leavevmode
\begin{enumerate}[label=(A\arabic*),ref=\textup{(A\arabic*)},leftmargin=2.6em]
\item\label{ass:data:domain} $\domain\subset\Rd$ is a bounded domain (open and connected) with Lipschitz boundary $\partial\domain$. The matrix $\Amat\in\Leb^\infty(\domain)^{d\times d}$ is symmetric and uniformly elliptic: 
\[
\Amat(\X)\vct{\xi}\cdot\vct{\xi}\ge\alpha\abs{\vct{\xi}}^2\] 
for a.a.\ $\X\in\domain$ and all $\vct{\xi}\in\Rd$, for some $\alpha>0$. The reaction coefficient $c\ge0$ is a constant.
\item\label{ass:data:data} $u_0\in H$, $f\in H$ with \[\fbar:=\ip{f}{1}\ne0,\] and $g\in\cIX{\lpb{2}}$. We put \[\gamma_g(t):=\scalk{g(t)}{1}{\partial\domain}.\]
\item\label{ass:data:m} $m(0)=m_0:=\ip{u_0}{1}$, and 
\[m-m_0=I_t^\beta\mu\]
 for some $\mu\in\Cont\I$. We put $\mu_0:=\mu(0)$.
\item\label{ass:data:FG} The functions $F,G\colon\I\times\domain\times\R\to\R$ are measurable in $\X$, continuous in $(t,z)$ for a.a.\ $\X$, and globally Lipschitz continuous in $z$: for a.a.\ $\X\in\domain$ and all $t\in\I$, $z,y\in\R$,
\begin{align*}
\abs{F(t,\X,z)-F(t,\X,y)}&\le L_F\abs{z-y},\\
\abs{G(t,\X,z)-G(t,\X,y)}&\le L_G\abs{z-y}.
\end{align*}
Moreover, $t\mapsto F(t,\cdot,0)$ and $t\mapsto G(t,\cdot,0)$ belong to $\cIX{H}$.
\end{enumerate}
\end{assumption}

The operators
$\Fn(t,z):=F(t,\cdot,z(\cdot))$ and
$\Gn(t,z):=G(t,\cdot,z(\cdot))$ are continuous from
$\I\times H$ into $H$ and satisfy
$\nrm{\Fn(t,z)-\Fn(t,y)}\le L_F\nrm{z-y}$ and
$\nrm{\Gn(t,z)-\Gn(t,y)}\le L_G\nrm{z-y}$. Consequently, for every
$z\in\cIX{H}$, the functions
$t\mapsto\Fn(t,z(t))$ and $t\mapsto\Gn(t,z(t))$ are continuous and
bounded on $\I$, since
$\nrm{\Fn(t,z(t))}\le L_F\nrm{z(t)}+\nrm{\Fn(t,0)}$ and similarly
for $\Gn$. We define
\begin{equation}\label{eq:N}
\Jop(z)(t):=\int_0^t\Gn\bigl(s,z(s)\bigr)\ds,
\qquad
\Nop(z)(t):=\Fn\bigl(t,z(t)\bigr)+\Jop(z)(t).
\end{equation}
Then $\Nop(z)\in\cIX{H}$, $\Jop(z)(0)=0$, and
\begin{equation}\label{eq:N-lipschitz}
\nrm{\Nop(z_1)(t)-\Nop(z_2)(t)}
\le
L_F\nrm{z_1(t)-z_2(t)}
+
L_G\int_0^t\nrm{z_1(s)-z_2(s)}\ds .
\end{equation}
These formulas also define $\Jop(z)$ and $\Nop(z)$ for strongly
measurable $z\in\Leb^\infty(0,T;H)$; then
$\Jop(z)\in\cIX{H}$, $\Nop(z)\in\Leb^\infty(0,T;H)$, and
\eqref{eq:N-lipschitz} holds for a.a.\ $t\in(0,T)$.

Finally, by \ref{ass:data:m}, we have
\[\Dcap m=\mu,\] since $g_{1-\beta}*g_\beta=1$; the value $\mu_0=\Dcap m(0)$ may be nonzero, which is the generic case, see \Cref{sec:layer}.

\subsection{The operator and its solution operators}\label{subsec:operators}

Let 
\[
\mathfrak a(v,w):=\ip{\Amat\nabla v}{\nabla w}+c\ip{v}{w}
\]
for $v,w\in V$, and let $A\in\L(V,V^*)$ be defined by
\[\dual{Av}{w}:=\mathfrak a(v,w).\]
We denote its part in $H$ by the
same symbol, i.e.\ $D(A):=\{v\in V:Av\in H\}$. Since $\domain$ is
bounded and Lipschitz, $V$ is compactly embedded in $H$, and $A$ is a
nonnegative self-adjoint operator in $H$ with compact resolvent. Since
$\domain$ is connected, $\ip{\Amat\nabla v}{\nabla v}=0$ if and only
if $v$ is constant, and $A1=c1$. Hence, there exists an orthonormal basis
$(\vphi_j)_{j\ge0}$ of $H$ with $A\vphi_j=\lambda_j\vphi_j$,
\[
c=\lambda_0<\lambda_1\le\lambda_2\le\dots\to\infty,
\qquad \vphi_0=\meas{\domain}^{-1/2}1.
\]

For $v\in H$, we write $v_j:=\ip{v}{\vphi_j}$. For $\theta\in\R$,
let $\DA{\theta}$ be the completion of
$\spanset\{\vphi_j:j\ge0\}$ with respect to the norm
\[
\nrm{v}_\theta
:=
\Bigl(\sum_{j\ge0}(1+\lambda_j)^{2\theta}\abs{v_j}^2\Bigr)^{1/2}.
\]
For $s>0$, the spectral power
$A^sv:=\sum_{j\ge0}\lambda_j^sv_j\vphi_j$ extends to a bounded
operator from $\DA{\theta}$ into $\DA{\theta-s}$ for every
$\theta\in\R$, and we set $A^0:=I$. For $\theta\ge0$,
$\DA{\theta}=\{v\in H:\nrm{v}_\theta<\infty\}$ is the domain of the
operator $A^\theta$, and
$\nrm{v}_\theta=\nrm{(I+A)^\theta v}$ is equivalent to the graph norm
$\bigl(\nrm{v}^2+\nrm{A^\theta v}^2\bigr)^{1/2}$ of $A^\theta$.
For $\theta>0$, $\DA{-\theta}$ is identified, with respect to the
pivot space $H$, with the dual of $\DA{\theta}$; writing
$\psi_j:=\dual{\psi}{\vphi_j}_{-\theta,\theta}$, the corresponding
duality pairing is
\[
\dual{\psi}{v}_{-\theta,\theta}
=
\sum_{j\ge0}\psi_jv_j,
\qquad
\psi\in\DA{-\theta},\quad v\in\DA{\theta}.
\]
For $\theta=0$, we set
$\dual{\psi}{v}_{0,0}:=\ip{\psi}{v}$. In particular, with equivalent
norms, $\DA{0}=H$, $\DA{1/2}=V$, $\DA{-1/2}=V^*$ and
$\DA{1}=D(A)$. For $\theta=1/2$, the subscripts are omitted, so that
$\dual{\cdot}{\cdot}$ denotes the duality pairing between $V^*$ and
$V$. Finally, since $A1=c1$,
$\ip{A^sv}{1}=c^s\ip{v}{1}$ for $v\in\DA{s}$ and $s>0$, with $0^s:=0$.

For $\gamma\in\R$, let $E_{\beta,\gamma}(z):=\sum_{k\ge0}z^k/\Gamma(\beta k+\gamma)$ be the Mittag-Leffler function. By spectral calculus, we define for $t>0$ and $a>-1$ the operators
\begin{equation}\label{eq:EKS}
\begin{gathered}
\Eop(t):=E_{\beta,1}(-t^\beta A),\qquad \Kop(t):=t^{\beta-1}E_{\beta,\beta}(-t^\beta A),\\ \Sop_a(t):=\Gamma(a+1)\,t^{a+\beta}E_{\beta,a+\beta+1}(-t^\beta A),
\end{gathered}
\end{equation}
i.e.\ $\Eop(t)v=\sum_jE_{\beta,1}(-\lambda_jt^\beta)v_j\vphi_j$, and similarly for $\Kop(t)$ and $\Sop_a(t)$, and $\Eop(0):=I$, $\Sop_a(0):=0$. They are the solution operators of $\Dcap y+Ay=q$: the mild solution with $y(0)=v$ is $\Eop(t)v+(\Kop*q)(t)$, and $\Sop_a(t)z=\int_0^t\Kop(t-s)s^az\ds$ is the response to the forcing $t^az$. On the constant function $1$, one has $\Eop(t)1=E_{\beta,1}(-ct^\beta)1$, $\Kop(t)1=k_c(t)1$ and $\Sop_a(t)1=s_{a,c}(t)1$ with
\begin{equation}\label{eq:kc}
k_c(t):=t^{\beta-1}E_{\beta,\beta}(-ct^\beta),\qquad s_{a,c}(t):=\Gamma(a+1)\,t^{a+\beta}E_{\beta,a+\beta+1}(-ct^\beta),
\end{equation}
and for $c=0$, $k_0=g_\beta$ and $s_{a,0}(t)=\frac{\Gamma(a+1)}{\Gamma(a+\beta+1)}t^{a+\beta}$. These and further properties, e.g.\ $\nrm{\Eop(t)}_{\L(H)}\le1$, $\nrm{\Kop(t)}_{\L(H)}\le g_\beta(t)$ and $\nrm{\Kop(t)}_{\L(V^*,H)}\le Ct^{\beta/2-1}$, are collected in \Cref{lem:operators} in \Cref{app:operators}, together with a uniqueness result for scalar fractional equations (\Cref{lem:scalar-uniqueness}).

\subsection{Weak formulation}\label{subsec:weak}

Let $\gfun\in\cIX{V^*}$ be defined by
 \[
 \dual{\gfun(t)}{\vphi}:=-\scalk{g(t)}{\vphi}{\partial\domain}
 \]
  for $\vphi\in V$; then 
  \[\dual{\gfun(t)}{1}=-\gamma_g(t).\] Multiplying \eqref{eq:pde} by $\vphi\in V$ and integrating by parts leads to the following definition.

\begin{definition}[Weak solution]\label{def:weak}
A pair $\{u,h\}$ is called a {weak solution} of \eqref{eq:pde}--\eqref{eq:measurement} if
\[
u\in\lpkIX{2}{V}\cap\Leb^\infty(0,T;H),\quad g_{1-\beta}*(u-u_0)\in\Wi^{1,2}(0,T;V^*),\quad h\in\Leb^2(0,T),
\]
and if, for a.a.\ $t\in(0,T)$,
\begin{equation}\label{eq:weak}
\dual{\pdt\big[g_{1-\beta}*(u-u_0)\big](t)}{\vphi}+\mathfrak a\big(u(t),\vphi\big)
=h(t)\ip{f}{\vphi}+\ip{\Nop(u)(t)}{\vphi}+\dual{\gfun(t)}{\vphi},\qquad\forall\vphi\in V,
\end{equation}
and $\ip{u(t)}{1}=m(t)$ for a.a.\ $t\in(0,T)$.
\end{definition}

Since $u\in\Leb^\infty(0,T;H)$, $\big(g_{1-\beta}*(u-u_0)\big)(t)\to0$ in $H$ as $t\searrow0$, so that the initial condition is encoded by $\big(g_{1-\beta}*(u-u_0)\big)(0)=0$. For direct problems, weak solutions of this type are obtained by Galerkin or Rothe methods, see e.g.\ \cite{Z09,Z19,KY18,VB20,VB21,MMAK19,KRY20}.

\section{Elimination of the source and well-posedness}
\label{sec:wellposed}

We eliminate the unknown source by means of the measurement and prove the well-posedness of the resulting direct problem with a nonlocal nonlinearity. Testing the equation with the constant function $1$ and using the measurement, we express $h$ in terms of $u$ and the data.

\begin{lemma}\label{lem:elimination}
Let \Cref{ass:data} hold, and let $\{u,h\}$ be a weak solution of \eqref{eq:pde}--\eqref{eq:measurement}. Then $h=\Theop(u)$ a.e.\ in $(0,T)$, where
\begin{equation}\label{eq:h-formula}
\Theop(u)(t):=\frac{\mu_c(t)+\gamma_g(t)-\ip{\Nop(u)(t)}{1}}{\fbar},\qquad \mu_c:=\mu+cm .
\end{equation}
\end{lemma}

\begin{proof}
We take $\vphi=1$ in \eqref{eq:weak}. Since $\ip{u(t)}{1}=m(t)$ and $m-m_0=I_t^\beta\mu$, we have $\dual{\pdt[g_{1-\beta}*(u-u_0)]}{1}=\pdt\big[g_{1-\beta}*(m-m_0)\big]=\pdt(1*\mu)=\mu$. Here, we use that $\psi\mapsto\dual{\psi}{1}$ is a bounded linear functional on $V^*$; hence it commutes with the convolution in time, which is a Bochner integral, and with the weak time derivative. Moreover, $\mathfrak a(u,1)=c\ip{u}{1}=cm$ and $\dual{\gfun}{1}=-\gamma_g$. Hence, $\mu+cm=h\fbar+\ip{\Nop(u)}{1}-\gamma_g$ a.e.
\end{proof}

We define
\[\Pf z:=z-\ip{z}{1}f/\fbar,\qquad z\in H.\]
Then $\Pf$ is the projection onto the subspace of functions with zero mean along the direction $f$: $\Pf f=0$, $\ip{\Pf z}{1}=0$, $\Pf^2=\Pf$, and $\nrm{\Pf}_{\L(H)}\le1+\meas{\domain}^{1/2}\nrm{f}/\abs{\fbar}$. By \eqref{eq:h-formula},
\begin{equation}\label{eq:reduced-forcing}
\Theop(u)f+\Nop(u)=\frac{f}{\fbar}\big(\mu_c+\gamma_g\big)+\Pf\Nop(u).
\end{equation}
Consequently, the state of a weak solution solves the {reduced problem}
\begin{equation}\label{eq:reduced}
\Dcap u+Au=\frac{f}{\fbar}\big(\mu_c+\gamma_g\big)+\Pf\Nop(u)+\gfun\quad\text{in }V^*,\qquad u(0)=u_0,
\end{equation}
in the weak sense of \Cref{def:weak}, i.e.\ \eqref{eq:weak} holds with $h(t)f+\Nop(u)(t)$ replaced by the right-hand side of \eqref{eq:reduced-forcing}. This is a direct problem with the nonlocal map $\Pf\Nop:\cIX{H}\to\cIX{H}$, which is globally Lipschitz. Since $\ip{\Pf z}{1}=0$, $\dual{Au}{1}=c\ip{u}{1}$, $\dual{\gfun}{1}=-\gamma_g$ and $\ip{f/\fbar}{1}=1$, the integral $M(t):=\ip{u(t)}{1}$ of a solution to \eqref{eq:reduced} satisfies $\Dcap M+cM=\mu_c=\Dcap m+cm$ (since $\Dcap m=\mu$) and $M(0)=m(0)$. Hence, \Cref{lem:scalar-uniqueness} yields $M=m$.

Next, we define mild solutions of the original inverse problem and then characterise them through the reduced equation.

\begin{definition}\label{def:mild}
A pair $\{u,h\}\in\cIX{H}\times\Cont\I$ is called a {mild solution} of \eqref{eq:pde}--\eqref{eq:measurement} if $\ip{u(t)}{1}=m(t)$ for all $t\in\I$ and
\begin{equation}\label{eq:mild}
u(t)=\Eop(t)u_0+\int_0^t\Kop(t-s)\big[h(s)f+\Nop(u)(s)+\gfun(s)\big]\ds,\qquad t\in\I.
\end{equation}
\end{definition}

By \Cref{lem:operators}~\ref{lem:operators:b}, the integral in \eqref{eq:mild} exists in $H$, although $\gfun(s)$ belongs only to $V^*$.

\begin{theorem}\label{thm:wellposed}
Let \Cref{ass:data} hold. Then \eqref{eq:pde}--\eqref{eq:measurement} has exactly one mild solution $\{u,h\}$. Moreover, $h=\Theop(u)$, and $u$ is the unique solution in $\cIX{H}$ of
\begin{equation}\label{eq:mild-reduced}
u(t)=\Eop(t)u_0+\int_0^t\Kop(t-s)\Big[\frac{f}{\fbar}\big(\mu_c(s)+\gamma_g(s)\big)+\Pf\Nop(u)(s)+\gfun(s)\Big]\ds .
\end{equation}
If $\{u^i,h^i\}$, $i=1,2$, are the mild solutions for the data $\{u_0^i,g^i,\mu^i\}$ and $m^i:=\ip{u_0^i}{1}+I_t^\beta\mu^i$, with $\Amat$, $f$, $F$ and $G$ fixed, then
\begin{multline}\label{eq:stability}
\nrm{u^1-u^2}_{\cIX{H}}+\nrm{h^1-h^2}_{\Cont\I}\\
\le C\Big(\nrm{u_0^1-u_0^2}+\nrm{g^1-g^2}_{\cIX{\lpb{2}}}+\nrm{\mu^1-\mu^2}_{\Cont\I}\Big),
\end{multline}
where $C$ depends only on $\domain$, $\Amat$, $c$, $\beta$, $T$, $f$, $L_F$ and $L_G$.
\end{theorem}

The proof applies Banach's fixed-point theorem to \eqref{eq:mild-reduced} in a weighted maximum norm and shows that $\ip{u(t)}{1}=m(t)$. The instantaneous $F$-term and the time-integrated $G$-term contribute the factors $L_F\sigma^{-\beta}$ and $L_G\sigma^{-1-\beta}$, respectively, to the contraction constant in \eqref{eq:contraction}. Without the exponential weight, the corresponding factors are of order $L_FT^\beta$ and $L_GT^{1+\beta}$ and need not be smaller than one. Since the weighted factors can be made arbitrarily small by choosing $\sigma$ sufficiently large, no additional time integral in front of $F$ is required compared to the previous analysis in \cite{HV22}.

\begin{proof}
\emph{Step 1: fixed point.}
For $z\in X:=\cIX{H}$, let $\mathcal Tz$ be the right-hand side of
\eqref{eq:mild-reduced} with $u$ replaced by $z$. By
\Cref{lem:operators}~\ref{lem:operators:e}, applied with
$\theta=1/2$, $\mathcal T$ maps $X$ into itself. We equip $X$ with
the equivalent norm
\[
\nrm{z}_\sigma:=\max_{t\in\I}\e^{-\sigma t}\nrm{z(t)},
\qquad \sigma>0.
\]
By \eqref{eq:N-lipschitz} and the definition of
$\nrm{\cdot}_\sigma$, we have
\[
\nrm{\Nop(z_1)(s)-\Nop(z_2)(s)}
\le
\left(
L_F\e^{\sigma s}
+
L_G\int_0^s\e^{\sigma r}\dr
\right)
\nrm{z_1-z_2}_\sigma.
\]
Hence,
\begin{equation}\label{thm:wellposed:step1:estimatePFN}
\nrm{\Pf\bigl(\Nop(z_1)-\Nop(z_2)\bigr)(s)}
\le
\nrm{\Pf}_{\L(H)}
\left(L_F+\frac{L_G}{\sigma}\right)
\e^{\sigma s}\nrm{z_1-z_2}_\sigma .
\end{equation}
Since $\nrm{\Kop(t-s)}_{\L(H)}\le g_\beta(t-s)$ and
$\int_0^\infty g_\beta(r)\e^{-\sigma r}\dr=\sigma^{-\beta}$, we
obtain
\begin{equation}\label{eq:contraction}
\nrm{\mathcal Tz_1-\mathcal Tz_2}_\sigma
\le
c_\sigma\nrm{z_1-z_2}_\sigma,
\qquad
c_\sigma:=
\nrm{\Pf}_{\L(H)}
\left(L_F+\frac{L_G}{\sigma}\right)\sigma^{-\beta}.
\end{equation}
We fix $\sigma$ such that $c_\sigma\le1/2$. Banach's fixed-point
theorem then gives a unique solution $u\in X$ of
\eqref{eq:mild-reduced}.

\emph{Step 2: measurement and source.}
Taking the inner product of \eqref{eq:mild-reduced} with $1$ and using
\Cref{lem:operators}~\ref{lem:operators:c}, together with the
self-adjointness of $\Eop(t)$, we have
$\ip{\Eop(t)u_0}{1}
=\ip{u_0}{\Eop(t)1}
=E_{\beta,1}(-ct^\beta)m_0$.
Moreover, $\ip{\Pf z}{1}=0$, $\ip{f/\fbar}{1}=1$ and
$\dual{\gfun}{1}=-\gamma_g$, so the terms containing $\gamma_g$
cancel and
\begin{equation}\label{thm:wellposed:step2:useful_result}
\ip{u(t)}{1}
=
E_{\beta,1}(-ct^\beta)m_0
+
\int_0^t k_c(t-s)\mu_c(s)\ds .
\end{equation}
Since $\Dcap m=\mu$, the function $m$ satisfies
$\Dcap m+cm=\mu_c$ with $m(0)=m_0$. By
\Cref{lem:operators}~\ref{lem:operators:e}, applied to the constant
mode, the right-hand side of
\eqref{thm:wellposed:step2:useful_result} satisfies the same scalar
problem, and \Cref{lem:scalar-uniqueness} gives
$\ip{u(t)}{1}=m(t)$. Let $h:=\Theop(u)$. Then $h\in\Cont\I$, and
\eqref{eq:reduced-forcing} shows that $u$ satisfies
\eqref{eq:mild}. Hence, $\{u,h\}$ is a mild solution.

\emph{Step 3: uniqueness.}
Let $\{u,h\}$ be a mild solution. Taking the inner product of
\eqref{eq:mild} with $1$ and using
\eqref{thm:wellposed:step2:useful_result}, we obtain
$k_c*\psi=0$, where
$\psi:=\mu_c-\fbar h-\ip{\Nop(u)}{1}+\gamma_g\in\Cont\I$. By
\Cref{lem:operators}~\ref{lem:operators:e},
$y:=k_c*\psi$ satisfies
$\pdt(g_{1-\beta}*y)+cy=\psi$. Since $y=0$, this equation gives
$\psi=0$, and hence $h=\Theop(u)$. By
\eqref{eq:reduced-forcing}, $u=\mathcal Tu$, so uniqueness follows
from Step~1.

\emph{Step 4: stability.}
Let $e:=u^1-u^2$, $\delta\mu:=\mu^1-\mu^2$,
$\delta g:=g^1-g^2$ and
$\delta\mu_c:=\mu_c^1-\mu_c^2=\delta\mu+c(m^1-m^2)$. By
Assumption~\ref{ass:data:m},
$m^i(t)=m_0^i+(g_\beta*\mu^i)(t)$ and
$m_0^i=\ip{u_0^i}{1}$. Hence,
\[
\abs{m^1(t)-m^2(t)}
\le
\meas{\domain}^{1/2}\nrm{u_0^1-u_0^2}
+
g_{\beta+1}(T)\nrm{\delta\mu}_{\Cont\I},
\]
and therefore
\begin{equation}\label{thm:wellposed:stability:muc}
\nrm{\delta\mu_c}_{\Cont\I}
\le
c\meas{\domain}^{1/2}\nrm{u_0^1-u_0^2}
+
\bigl(1+cg_{\beta+1}(T)\bigr)
\nrm{\delta\mu}_{\Cont\I}.
\end{equation}
Subtracting the two reduced mild equations gives
\[
\begin{aligned}
e(t)
&=
\Eop(t)(u_0^1-u_0^2)\\
&\quad+
\int_0^t\Kop(t-s)
\Big[
\frac{f}{\fbar}\bigl(\delta\mu_c+\gamma_{\delta g}\bigr)
+\Pf\bigl(\Nop(u^1)-\Nop(u^2)\bigr)
+\gfun^1-\gfun^2
\Big](s)\ds .
\end{aligned}
\]
We use the bounds
$\abs{\gamma_{\delta g}}\le
\meas{\partial\domain}^{1/2}\nrm{\delta g}_{\lpb{2}}$ and
$\nS{\gfun^1-\gfun^2}\le C\nrm{\delta g}_{\lpb{2}}$, where the
second follows from the trace theorem, together with
$\nrm{\Eop(t)}_{\L(H)}\le1$,
$\nrm{\Kop(t)}_{\L(H)}\le g_\beta(t)$,
$\nrm{\Kop(t)}_{\L(V^*,H)}\le Ct^{\beta/2-1}$ and
\eqref{thm:wellposed:step1:estimatePFN}. Multiplying by
$\e^{-\sigma t}$ and using
$\e^{-\sigma t}\le\e^{-\sigma(t-s)}$ for $0\le s\le t$, as well as
$\int_0^\infty g_\beta(r)\e^{-\sigma r}\dr=\sigma^{-\beta}$ and
$\int_0^\infty r^{\beta/2-1}\e^{-\sigma r}\dr
=\Gamma(\beta/2)\sigma^{-\beta/2}$, we find that the $H$-valued
data term is bounded by
$C\sigma^{-\beta}
(\nrm{\delta\mu_c}_{\Cont\I}
+\nrm{\delta g}_{\cIX{\lpb{2}}})$, while the $V^*$-valued boundary
term is bounded by
$C\sigma^{-\beta/2}\nrm{\delta g}_{\cIX{\lpb{2}}}$. The nonlinear
term is bounded by
$c_\sigma\nrm{e}_\sigma\le\frac12\nrm{e}_\sigma$. Consequently,
\[
\nrm{e}_\sigma
\le
\nrm{u_0^1-u_0^2}
+
C\bigl(
\nrm{\delta\mu_c}_{\Cont\I}
+\nrm{\delta g}_{\cIX{\lpb{2}}}
\bigr)
+
\frac12\nrm{e}_\sigma.
\]
Here $\sigma$ is fixed as in Step~1, so its powers are absorbed into
$C$. Absorbing the last term and using
$\nrm{e}_{\cIX{H}}\le\e^{\sigma T}\nrm{e}_\sigma$, we obtain
\[
\nrm{e}_{\cIX{H}}
\le
C\bigl(
\nrm{u_0^1-u_0^2}
+\nrm{\delta\mu_c}_{\Cont\I}
+\nrm{\delta g}_{\cIX{\lpb{2}}}
\bigr).
\]
Together with \eqref{thm:wellposed:stability:muc}, this yields
\begin{equation}\label{thm:wellposed:stability:u}
\nrm{u^1-u^2}_{\cIX{H}}
\le
C\bigl(
\nrm{u_0^1-u_0^2}
+\nrm{\delta\mu}_{\Cont\I}
+\nrm{\delta g}_{\cIX{\lpb{2}}}
\bigr).
\end{equation}
Finally, \eqref{eq:h-formula} and \eqref{eq:N-lipschitz} give, for
every $t\in\I$,
\[
\abs{h^1(t)-h^2(t)}
\le
\abs{\fbar}^{-1}
\Bigl(
\abs{\delta\mu_c(t)}
+\abs{\gamma_{\delta g}(t)}
+\meas{\domain}^{1/2}(L_F+L_GT)\nrm{e}_{\cIX{H}}
\Bigr).
\]
Taking the maximum over $t\in\I$ and using
\eqref{thm:wellposed:stability:muc} and
\eqref{thm:wellposed:stability:u} proves the asserted stability
estimate.
\end{proof}

Finally, weak and mild solutions coincide; in particular, the weak solution is unique. The proof uses \Cref{lem:scalar-uniqueness} and the existence theory of \cite{Z09}.

\begin{theorem}\label{thm:weak-mild}
Let \Cref{ass:data} hold. Every weak solution of \eqref{eq:pde}--\eqref{eq:measurement} has a representative that is the mild solution of \Cref{thm:wellposed}. Conversely, the mild solution has the regularity required in \Cref{def:weak} and is a weak solution. In particular, \eqref{eq:pde}--\eqref{eq:measurement} has exactly one weak solution.
\end{theorem}

\begin{proof}
\emph{Weak solutions are mild.}
Let $\{u,h\}$ be a weak solution. By \Cref{lem:elimination},
$h=\Theop(u)$ a.e., and $\Theop(u)\in\Leb^\infty(0,T)$ since
$u\in\Leb^\infty(0,T;H)$. Hence,
$q:=hf+\Nop(u)+\gfun$ belongs to
$\Leb^\infty(0,T;H)+\cIX{V^*} \subset\Leb^\infty(0,T;V^*)$. Since
$\mathfrak a(u,\vphi_j)=\lambda_ju_j$, taking
$\vphi=\vphi_j$ in \eqref{eq:weak} shows that
$u_j:=\ip{u}{\vphi_j}$ satisfies
\[
\pdt\bigl[g_{1-\beta}*(u_j-u_{0,j})\bigr]
+\lambda_ju_j=q_j
\quad\text{a.e.},\qquad
\bigl(g_{1-\beta}*(u_j-u_{0,j})\bigr)(0)=0,
\]
where $q_j:=\dual{q}{\vphi_j}$. By the variation-of-constants formula,
see \Cref{lem:operators}~\ref{lem:operators:e}, the coefficient
$\hat u_j$ of
$\hat u(t):=\Eop(t)u_0+(\Kop*q)(t)$ satisfies the same scalar problem,
and \Cref{lem:scalar-uniqueness} gives $u_j=\hat u_j$ a.e.\ for every $j$. The corresponding exceptional null set may depend on $j$; taking their countable union, we obtain a null set $\mathcal Z\subset(0,T)$ such that $u_j(t)=\hat u_j(t)$ for all $j$ and all $t\notin\mathcal Z$. By completeness of $(\vphi_j)$ in $H$, this implies $u(t)=\hat u(t)$ for every $t\notin\mathcal Z$.
Since $u=\hat u$ a.e., the definitions of $\Nop$ and $\Theop$ give $\Nop(u)=\Nop(\hat u)$ and $h=\Theop(u)=\Theop(\hat u)$ a.e. Hence, the representation $\hat u=\Eop(\cdot)u_0+\Kop*q$ is precisely \eqref{eq:mild} with $h=\Theop(\hat u)$. Moreover, the properties of the solution operators yield $\hat u\in\cIX{H}$, and therefore $\Theop(\hat u)\in\Cont\I$. Finally, since $\ip{u(t)}{1}=m(t)$ a.e.\ and both $t\mapsto\ip{\hat u(t)}{1}$ and $m$ are continuous, we have $\ip{\hat u(t)}{1}=m(t)$ for every $t\in\I$. Thus $\{\hat u,\Theop(\hat u)\}$ is a mild solution and represents the original weak solution.

\emph{Mild solutions are weak.}
Let $\{u,h\}$ be the mild solution and set
$q:=hf+\Nop(u)+\gfun\in\cIX{V^*}$. To obtain a coercive form also
when $c=0$, we apply \cite[Theorem~3.1]{Z09} to
$\mathfrak a_1:=\mathfrak a+\ip{\cdot}{\cdot}$, which is associated
with $A+I$. Indeed, $V$ and $H$ are separable, $V$ is densely
  embedded in $H$ and infinite-dimensional, $\mathfrak a_1$ is bounded
and coercive on $V$, $g_{1-\beta}$ is nonnegative and nonincreasing
with $g_{1-\beta}*g_\beta=1$, and $(\vphi_j)$ provides a Galerkin
basis. Since $q+u\in\cIX{V^*}\subset\lpkIX{2}{V^*}$ and $u_0\in H$,
the cited theorem yields a weak solution $y\in\lpkIX{2}{V}$ of
\[
\pdt\bigl[g_{1-\beta}*(y-u_0)\bigr]+(A+I)y=q+u
\quad\text{in }V^*\text{ a.e.},
\]
with $g_{1-\beta}*(y-u_0)\in\Wi^{1,2}(0,T;V^*)$ vanishing at
$t=0$. Testing with $\vphi_j$ gives
\[
\pdt\bigl[g_{1-\beta}*(y_j-u_{0,j})\bigr]
+(\lambda_j+1)y_j=q_j+u_j
\quad\text{a.e.}
\]
On the other hand, since
$hf+\Nop(u)\in\cIX{H}$ and
$\gfun\in\cIX{\DA{-1/2}}$,
\Cref{lem:operators}~\ref{lem:operators:e}, applied with
$\theta=1/2$ and forcing $q$, shows that
\[
\pdt\bigl[g_{1-\beta}*(u_j-u_{0,j})\bigr]
+\lambda_ju_j=q_j
\quad\text{a.e.}
\]
Adding $u_j$ to both sides, we see that $u_j$ satisfies the same
equation as $y_j$. Thus $y_j-u_j$ satisfies the homogeneous scalar
equation with coefficient $\lambda_j+1$ and zero initial condition
in the sense of \Cref{lem:scalar-uniqueness}. Hence,
\Cref{lem:scalar-uniqueness} gives $y_j=u_j$ a.e.\ for every $j$,
and the countable-union argument used above yields $y=u$ a.e.
Consequently, $u\in\lpkIX{2}{V}$,
$g_{1-\beta}*(u-u_0)\in\Wi^{1,2}(0,T;V^*)$, and the latter function
vanishes at $t=0$. Substituting $y=u$ into the equation for $y$ gives
\[
\pdt\bigl[g_{1-\beta}*(u-u_0)\bigr]+Au=q
\quad\text{in }V^*\text{ a.e.},
\]
which is precisely \eqref{eq:weak}. The measurement condition already
holds for the mild solution, so $\{u,h\}$ is a weak solution.
Uniqueness of weak solutions follows from \Cref{thm:wellposed}.
\end{proof}

\section{The initial layer}
\label{sec:layer}

In this section, we subtract the response to the boundary flux and describe the behaviour of $u$ and $h$ near $t=0$.

\subsection{Response to the boundary flux}\label{subsec:response}

To make the boundary condition homogeneous, we first choose a spatial
lift $\ell$ with the prescribed flux, so that $u-\ell$ has homogeneous
boundary data. Since $\ell$ is constructed only from the boundary
condition, it does not in general satisfy the time-fractional evolution
equation associated with the boundary contribution. We therefore
correct it by adding the response to its remaining forcing defect. This
construction requires $\hk{2}$-regularity of the Neumann problem; the
following assumptions are stronger than those of
\Cref{thm:wellposed} and are used only for the initial-layer analysis.

\begin{assumption}\label{ass:lift}
The boundary $\partial\domain$ is of class $\Cont^{1,1}$ and
$\Amat\in\Cont^{0,1}(\overline\domain)^{d\times d}$, so that
\[
D(A)
=
\{v\in\hk{2}:\ \Amat\nabla v\cdot\normal=0
  \text{ on }\partial\domain\},
\]
see \cite[Theorem~2.2.2.5]{Gr85}. The flux admits a lift
$\ell\in\Cont^2(\I;\hk{2})$ satisfying
\begin{equation}\label{eq:lift}
-\diver\bigl(\Amat\nabla\ell(t)\bigr)
=
\frac{\gamma_g(t)}{\meas{\domain}},
\qquad
-\Amat\nabla\ell(t)\cdot\normal=g(t)
\quad\text{on }\partial\domain,
\qquad
\ip{\ell(t)}{1}=0 .
\end{equation}
\end{assumption}

Integrating \eqref{eq:lift} over $\domain$ shows that
$\gamma_g(t)/\meas{\domain}$ is the only constant right-hand side
compatible with the flux. With this choice, the Neumann problem has a
weak solution in $\hk{1}$, and the zero-mean condition fixes its
additive constant. Moreover, $\ell(t)$ solves
$-\diver(\Amat\nabla\ell(t))+\ell(t)
=\gamma_g(t)/\meas{\domain}+\ell(t)$ with the same flux. Hence,
\cite[Corollary~2.2.2.6]{Gr85} gives $\ell(t)\in\hk{2}$ and bounded
dependence of $\ell(t)$ on the flux from
$\Hi^{1/2}(\partial\domain)$ into $\hk{2}$. In particular,
$\ell\in\Cont^2(\I;\hk{2})$ if
$g\in\Cont^2(\I;\Hi^{1/2}(\partial\domain))$. Fluxes with a
power-type singularity in time, as in \cite{HV22}, are treated in
\Cref{subsec:singular-flux}.

The lift has the prescribed boundary flux, but it does not generally
satisfy the evolution equation corresponding to the boundary terms in
\eqref{eq:reduced}. Indeed, \eqref{eq:lift} and integration by parts
give
\[
A\ell(t)
=
\frac{\gamma_g(t)}{\meas{\domain}}\,1
+c\,\ell(t)+\gfun(t)
\quad\text{in }V^*.
\]
We therefore define
\begin{equation}\label{eq:pg}
\begin{gathered}
p_g(t)
:=
\frac{f}{\fbar}\gamma_g(t)
-\frac{\gamma_g(t)}{\meas{\domain}}\,1
-\Dcap\ell(t)-c\,\ell(t),\\
z_g:=\Kop*p_g,\qquad
b_g:=\ell+z_g,\qquad
b_0:=\ell(0),\qquad
S_g:=b_g-b_0 .
\end{gathered}
\end{equation}
By construction, $\Dcap\ell+A\ell=\frac{f}{\fbar}\gamma_g+\gfun-p_g$, while $z_g=\Kop*p_g$ is the zero-initial-value response to $p_g$, i.e.\ $\Dcap z_g+Az_g=p_g$ and $z_g(0)=0$. Hence, $b_g=\ell+z_g$ has the prescribed boundary flux, $b_g(0)=\ell(0)=b_0$, and \[ \Dcap b_g+Ab_g = \frac{f}{\fbar}\gamma_g+\gfun. \] The following lemma establishes its regularity and initial expansion.

\begin{lemma}\label{lem:response}
Let \Cref{ass:data,ass:lift} hold. Then
\[
b_g\in
\cIX{H}\cap\Wi^{1,1}(0,T;H)\cap\Cont^1((0,T];H),
\]
$\ip{b_g(t)}{1}=0$, and $b_g(t)-\ell(t)\in D(A)$ for $t>0$.
Moreover,
\begin{equation}\label{eq:response-bounds}
\nrm{S_g(t)}\le Ct^\beta,\qquad
\nrm{b_g^{\prime}(t)}\le Ct^{\beta-1},\qquad
S_g(t)
=
\frac{t^\beta}{\Gamma(1+\beta)}p_g(0)+\oo{t^\beta}
\quad(t\searrow0).
\end{equation}
Finally, $b_g$ is the mild solution of
$\Dcap b+Ab=\frac{f}{\fbar}\gamma_g+\gfun$ with $b(0)=b_0$, that is,
\begin{equation}\label{eq:response-mild}
b_g(t)
=
\Eop(t)b_0
+
\int_0^t
\Kop(t-s)
\left[
\frac{f}{\fbar}\gamma_g(s)+\gfun(s)
\right]\ds .
\end{equation}
\end{lemma}

\begin{proof}
Since $\Dcap\ell=I_t^{1-\beta}\ell^{\prime}$, we have
$(\Dcap\ell)^{\prime}(t)
=g_{1-\beta}(t)\ell^{\prime}(0)
+I_t^{1-\beta}\ell^{\prime\prime}(t)$. Since
$\ell\in\Cont^2(\I;\hk{2})$ and
$g_{1-\beta}(t)=t^{-\beta}/\Gamma(1-\beta)$, the definition of
$p_g$ gives
$\nrm{p_g^{\prime}(t)}\le C(1+t^{-\beta})$. As
$t^{-\beta}\in\Leb^1(0,T)$, it follows that
$p_g\in\Wi^{1,1}(0,T;H)$. Moreover, since
$\Dcap\ell(0)=0$,
\[
p_g(0)
=
\frac{f}{\fbar}\gamma_g(0)
-\frac{\gamma_g(0)}{\meas{\domain}}\,1
-c\,\ell(0) \in H.
\]
Since $p_g=p_g(0)+1*p_g^{\prime}$,
\Cref{lem:operators}~\ref{lem:operators:d} and
\Cref{lem:K-convolution} give
\[
z_g
=
\Kop*p_g
=
\Sop_0(\cdot)p_g(0)+\Sop_0*p_g^{\prime}.
\]
Moreover, $p_g^{\prime}\in\Leb^1(0,T;H)$ and is bounded on
$(\eps,T)$ for every $\eps>0$, so \Cref{lem:K-convolution} yields
\[
z_g^{\prime}(t)
=
\Kop(t)p_g(0)+(\Kop*p_g^{\prime})(t),
\qquad
z_g\in\Wi^{1,1}(0,T;H)\cap\Cont^1((0,T];H).
\]
Using $\nrm{\Kop(t)}_{\L(H)}\le Ct^{\beta-1}$ and
$\nrm{p_g^{\prime}(s)}\le C(1+s^{-\beta})$, we obtain for $0<t\le T$ that
\[
\nrm{z_g^{\prime}(t)} \le Ct^{\beta-1} +C\int_0^t(t-s)^{\beta-1}(1+s^{-\beta})\ds =C\left(t^{\beta-1}+\frac{t^\beta}{\beta} +B(1-\beta,\beta)\right) \le Ct^{\beta-1}. 
\]
Since $z_g(0)=0$, it follows that $\nrm{z_g(t)}\le Ct^\beta$.
Moreover,
\[
S_g(t)=b_g(t)-b_0=\ell(t)-\ell(0)+z_g(t).
\]
Since $\nrm{\ell(t)-\ell(0)}\le Ct$, we obtain
$\nrm{S_g(t)}\le Ct^\beta$, and
$b_g^{\prime}=\ell^{\prime}+z_g^{\prime}$ gives
$\nrm{b_g^{\prime}(t)}\le Ct^{\beta-1}$. This proves the first two
estimates in \eqref{eq:response-bounds}.
Furthermore, $\nrm{\Sop_0(t)}_{\L(H)}\le Ct^\beta$ and
$\nrm{p_g^{\prime}(s)}\le C(1+s^{-\beta})$ give for $0<t\le T$ that
\[
\nrm{(\Sop_0*p_g^{\prime})(t)}
\le C\int_0^t(t-s)^\beta(1+s^{-\beta})\ds
=C\left(\frac{t^{\beta+1}}{\beta+1}+tB(1-\beta,\beta+1)\right)
\le Ct.
\]
Hence, since
$t^{-\beta}\Sop_0(t)
=E_{\beta,\beta+1}(-t^\beta A)$ converges strongly to
$I/\Gamma(1+\beta)$ as $t\searrow0$, the identity
\[
\frac{S_g(t)}{t^\beta}
=
\frac{\ell(t)-\ell(0)}{t^\beta}
+t^{-\beta}\Sop_0(t)p_g(0)
+\frac{(\Sop_0*p_g^{\prime})(t)}{t^\beta}
\]
and the fact that the first and third terms tend to zero in $H$ give
the expansion in \eqref{eq:response-bounds}.
Moreover, $\Sop_0(t)$ maps $H$ into $D(A)$ by \Cref{lem:operators}~\ref{lem:operators:a}, and hence $\Sop_0(t)p_g(0)\in D(A)$ for $t>0$. Furthermore, \Cref{lem:K-convolution}, applied with $\psi=p_g^{\prime}$, gives $(\Sop_0*p_g^{\prime})(t)\in D(A)$. Therefore, $b_g(t)-\ell(t) = z_g(t)\in D(A)$ for $t>0$.
Since $\ip{\ell(t)}{1}=0$ for every $t\in\I$, we also have $\ip{\Dcap\ell(t)}{1} =\Dcap\ip{\ell(t)}{1}=0$. Together with
$\ip{f/\fbar}{1}=\ip{1/\meas{\domain}}{1}=1$, the definition of
$p_g$ therefore yields $\ip{p_g(t)}{1}=0$. Hence,
\Cref{lem:operators}~\ref{lem:operators:c} gives
$\ip{z_g(t)}{1}
=(k_c*\ip{p_g}{1})(t)=0$, and consequently
$\ip{b_g(t)}{1}=0$.
Finally, \eqref{eq:lift} and integration by parts give
$A\ell=(\gamma_g/\meas{\domain})1+c\,\ell+\gfun$ in $V^*$, and
therefore
$\Dcap\ell+A\ell
=\frac{f}{\fbar}\gamma_g+\gfun-p_g$.
Since $\ell$ is smooth in time, the variation-of-constants formula
and \Cref{lem:scalar-uniqueness}, applied to its spectral
coefficients, yield
\[
\ell(t)
=
\Eop(t)b_0
+
\Kop*
\left[
\frac{f}{\fbar}\gamma_g+\gfun-p_g
\right](t).
\]
Adding $z_g=\Kop*p_g$ proves \eqref{eq:response-mild}.
\end{proof}

Let $\{u,h\}$ be the solution of \Cref{thm:wellposed}, and define
\begin{equation}\label{eq:w}
w:=u-b_g,\qquad w_0:=u_0-b_0.
\end{equation}
Since $u,b_g\in\cIX{H}$ and $b_g(0)=b_0$, we have
$w\in\cIX{H}$ and $w(0)=w_0$. By
\eqref{eq:mild-reduced} and \eqref{eq:response-mild},
$\ip{w(t)}{1}=m(t)$ and
\begin{equation}\label{eq:w-mild}
w(t)
=
\Eop(t)w_0
+
\int_0^t\Kop(t-s)Q(s)\ds,
\qquad
Q:=\frac{f}{\fbar}\mu_c+\Pf\Nop(u).
\end{equation}
In contrast to \eqref{eq:mild-reduced}, the forcing $Q$ takes its
values in $H$, since the boundary contribution has been absorbed into
$b_g$. Moreover,
$u(t)-u_0=[w(t)-w_0]+S_g(t)$, so the expansion of $u$ in
\Cref{thm:regularity} will follow by combining the behaviour of $w$
near $t=0$ with the expansion of $S_g$ in
\eqref{eq:response-bounds}.

\subsection{Initial values and compatibility}\label{subsec:initial-values}

Since $\Jop(u)(0)=0$, \eqref{eq:h-formula} gives the initial value
of the source,
\begin{equation}\label{eq:h0}
h_0:=h(0)
=
\frac{\mu_c(0)+\gamma_g(0)-\ip{\Fn(0,u_0)}{1}}{\fbar},
\qquad
\mu_c(0)=\mu_0+cm_0.
\end{equation}
We next identify the coefficient of the initial layer, i.e.\ of the
leading non-smooth term of $u(t)$ near $t=0$. Assuming
$w_0\in D(A)$, we define
\begin{equation}\label{eq:G0}
G_0
:=
Q(0)-Aw_0
=
\frac{f}{\fbar}\mu_c(0)+\Pf\Fn(0,u_0)-Aw_0
\in H,
\qquad
\mathfrak G_0:=G_0+p_g(0).
\end{equation}
Since $\ip{p_g(0)}{1}=0$, $\ip{b_0}{1}=0$ and
$\ip{Aw_0}{1}=c\ip{w_0}{1}=cm_0$, we have
$\ip{G_0}{1}=\ip{\mathfrak G_0}{1}=\mu_0$.
Moreover, $\Dcap\ell(0)=0$, and since
$w_0=u_0-\ell(0)\in D(A)$, \eqref{eq:lift} gives
\[
Aw_0
=
-\diver\bigl(\Amat\nabla u_0\bigr)+cu_0
-\frac{\gamma_g(0)}{\meas{\domain}}\,1-c\,\ell(0).
\]
Inserting this identity and
$\Pf\Fn(0,u_0)
=\Fn(0,u_0)-\ip{\Fn(0,u_0)}{1}f/\fbar$
into \eqref{eq:G0}, and using \eqref{eq:h0}, we obtain
\begin{equation}\label{eq:G0-full}
\mathfrak G_0
=
h_0f+\Fn(0,u_0)
+\diver\bigl(\Amat\nabla u_0\bigr)-cu_0.
\end{equation}
Thus $\mathfrak G_0$ is the defect of the original equation
\eqref{eq:pde} at $t=0$ when the Caputo derivative is omitted.
The coefficient $G_0=\mathfrak G_0-p_g(0)$ is the corresponding
defect of the equation for $w=u-b_g$, after the boundary response has
been subtracted. Formally, $\Dcap u(0)=\mathfrak G_0$.
\Cref{thm:regularity} makes this precise by proving that the initial
layer has the leading term
\[
u(t)-u_0
=
\frac{t^\beta}{\Gamma(1+\beta)}\mathfrak G_0+\oo{t^\beta}
\qquad (t\searrow0).
\]
Finally, $w_0\in D(A)$ means that $u_0\in\hk{2}$ and
$-\Amat\nabla u_0\cdot\normal=g(0)$ on $\partial\domain$, so the
initial value is compatible with the boundary flux. The stronger
compatibility condition of \cite{SS16}, namely that the full equation
holds at $t=0$, is equivalent to $\mathfrak G_0=0$; in that case, the
leading initial-layer term vanishes.

\begin{assumption}\label{ass:time}
\leavevmode
\begin{enumerate}[label=(T\arabic*),ref=\textup{(T\arabic*)},leftmargin=2.6em]
\item\label{ass:time:mu} $\mu_c\in\Cont^1((0,T])$, and there are $\rho>0$ and $C_\mu$ such that $\abs{\mu_c(t)-\mu_c(0)}\le C_\mu t^\rho$ and $\abs{\mu_c^{\prime}(t)}\le C_\mu t^{\rho-1}$ for $t\in(0,T]$.
\item\label{ass:time:FG} For every $R>0$, there is $M_R$ such that $\nrm{\Fn(t,z)-\Fn(s,z)}+\nrm{\Gn(t,z)-\Gn(s,z)}\le M_R\abs{t-s}$ for $s,t\in\I$ and $\nrm{z}\le R$.
\end{enumerate}
\end{assumption}

\begin{theorem}\label{thm:regularity}
Let \Cref{ass:data,ass:lift,ass:time} hold, and let
$w_0\in D(A)$. Then
$u\in\Wi^{1,1}(0,T;H)\cap\Cont^1((0,T];H)$ and, for $t\in(0,T]$,
\begin{equation}\label{eq:u-regularity}
\nrm{u(t)-u_0}\le Ct^\beta,\quad
\nrm{u^{\prime}(t)}\le Ct^{\beta-1},\quad
u(t)
=
u_0+\frac{t^\beta}{\Gamma(1+\beta)}\mathfrak G_0
+\oo{t^\beta}
\quad(t\searrow0).
\end{equation}
Moreover, $h\in\Wi^{1,1}(0,T)$ and
\[
\abs{h^{\prime}(t)}
\le
C\bigl(t^{\rho-1}+t^{\beta-1}\bigr)
\]
for a.a.\ $t\in(0,T)$. If $F$ is independent of $z$, then
$\abs{h^{\prime}(t)}
\le
C\bigl(t^{\rho-1}+1\bigr)$. 
\end{theorem}

The proof estimates the shifts $w(t+\delta)-w(t)$ by a Gronwall
inequality for weakly singular kernels.

\begin{proof}
\emph{Initial H\"older bound.}
Since $u\in\cIX{H}$, we can fix $R>0$ with
$\nrm{u(t)}\le R$ for all $t\in\I$, and we let $M:=M_R$. From
\eqref{eq:w-mild}, using
$\Eop(t)w_0-w_0=-\Sop_0(t)Aw_0$ and
$\int_0^t\Kop(t-s)Q(0)\ds=\Sop_0(t)Q(0)$, see
\Cref{lem:operators}~\ref{lem:operators:d}, we obtain
\begin{equation}\label{eq:w-shifted}
w(t)-w_0
=
\Sop_0(t)G_0
+
\int_0^t\Kop(t-s)\bigl[Q(s)-Q(0)\bigr]\ds .
\end{equation}
Since $Q$ is bounded and
$\nrm{\Kop(t)}_{\L(H)}\le g_\beta(t)$, we have
\[
\nrm{\int_0^t\Kop(t-s)\bigl[Q(s)-Q(0)\bigr]\ds}
\le
2\max_{s\in\I}\nrm{Q(s)}\,g_{1+\beta}(t)
\le Ct^\beta.
\]
Together with $\nrm{\Sop_0(t)}_{\L(H)}\le Ct^\beta$,
\eqref{eq:w-shifted} gives $\nrm{w(t)-w_0}\le Ct^\beta$. Since
$u(t)-u_0=[w(t)-w_0]+S_g(t)$, \eqref{eq:response-bounds} yields
$\nrm{u(t)-u_0}\le Ct^\beta$.

\emph{Derivative bound by shifts.}
For $0<\delta<T$ and $t\in(0,T-\delta]$, let
$d_\delta(t):=\nrm{w(t+\delta)-w(t)}$. Evaluating
\eqref{eq:w-shifted} at $t+\delta$ and $t$ and subtracting, we obtain,
with $R_Q(s):=Q(s)-Q(0)$,
\[
\begin{aligned}
w(t+\delta)-w(t)
={}&
\bigl[\Sop_0(t+\delta)-\Sop_0(t)\bigr]G_0\\
&+
\int_0^{t+\delta}\Kop(t+\delta-s)R_Q(s)\ds
-
\int_0^t\Kop(t-s)R_Q(s)\ds .
\end{aligned}
\]
Since $\Sop_0(t)=\int_0^t\Kop(r)\dr$, the first term equals
$\int_t^{t+\delta}\Kop(r)G_0\dr$. Splitting the first convolution at
$s=\delta$ and using $r=s-\delta$ in the integral over
$(\delta,t+\delta)$ gives
\[
\int_0^{t+\delta}\Kop(t+\delta-s)R_Q(s)\ds
=
\int_0^\delta\Kop(t+\delta-s)R_Q(s)\ds
+
\int_0^t\Kop(t-r)R_Q(r+\delta)\dr .
\]
Subtracting the remaining convolution, we arrive at
\[
\begin{aligned}
w(t+\delta)-w(t)
={}&
\int_t^{t+\delta}\Kop(r)G_0\dr
+
\int_0^\delta\Kop(t+\delta-s)\bigl[Q(s)-Q(0)\bigr]\ds\\
&+
\int_0^t\Kop(t-s)\bigl[Q(s+\delta)-Q(s)\bigr]\ds .
\end{aligned}
\]
In the first term, $r\in[t,t+\delta]$, while in the second,
$t+\delta-s\ge t$ for $s\in[0,\delta]$. Since $g_\beta$ is decreasing,
$\nrm{\Kop(r)}_{\L(H)}\le g_\beta(r)\le g_\beta(t)$ whenever
$r\ge t$. As both integration intervals have length $\delta$ and
$Q$ is bounded, the first two terms are bounded by
$C\delta g_\beta(t)\le C\delta t^{\beta-1}$.
For the last term, we estimate separately the increments of
$\mu_c$, $\Fn(\cdot,u)$ and $\Jop(u)$. By
\ref{ass:time:mu}, for $s>0$,
\[
\abs{\mu_c(s+\delta)-\mu_c(s)}
\le
C_\mu\int_s^{s+\delta}r^{\rho-1}\dr
\le
C\delta s^{\min\{\rho,1\}-1}.
\]
Inserting and subtracting $\Fn(s+\delta,u(s))$, and using
\ref{ass:time:FG} and the Lipschitz continuity in $z$, we obtain
\[
\nrm{\Fn(s+\delta,u(s+\delta))-\Fn(s,u(s))}
\le
L_F\nrm{u(s+\delta)-u(s)}+M\delta.
\]
Since $u=w+b_g$, this gives
\[
\nrm{\Fn(s+\delta,u(s+\delta))-\Fn(s,u(s))}
\le
M\delta
+
L_F\bigl(d_\delta(s)+\nrm{b_g(s+\delta)-b_g(s)}\bigr).
\]
Moreover, \eqref{eq:response-bounds} gives
\[
\nrm{b_g(s+\delta)-b_g(s)}
\le
\int_s^{s+\delta}\nrm{b_g^{\prime}(r)}\dr
\le
C\delta s^{\beta-1}.
\]
Finally,
$\Jop(u)(s+\delta)-\Jop(u)(s)
=\int_s^{s+\delta}\Gn(r,u(r))\dr$, and hence
\[
\nrm{\Jop(u)(s+\delta)-\Jop(u)(s)}
\le
\delta\max_{r\in\I}\nrm{\Gn(r,u(r))}
\le C\delta,
\]
since $\Gn(\cdot,u(\cdot))$ is bounded on $\I$. Consequently,
\[
\nrm{Q(s+\delta)-Q(s)}
\le
\nrm{\Pf}_{\L(H)}L_Fd_\delta(s)
+
C\delta\bigl(
s^{\min\{\rho,1\}-1}+s^{\beta-1}+1
\bigr).
\]
Substituting this estimate into the last term of the shift identity and
using $\nrm{\Kop(t-s)}_{\L(H)}\le g_\beta(t-s)$, the data-dependent
contributions are of the form
\[
\delta\int_0^t g_\beta(t-s)s^{\eta-1}\ds,
\qquad
\eta\in\{\min\{\rho,1\},\beta,1\}.
\]
Since $\int_0^tg_\beta(t-s)s^{\eta-1}\ds
=
\Gamma(\eta)g_{\beta+\eta}(t)
\le Ct^{\beta-1}$ for $\eta\in(0,1]$,
we obtain
\[
d_\delta(t)
\le
C\delta t^{\beta-1}
+
C\int_0^tg_\beta(t-s)d_\delta(s)\ds,
\qquad t\in(0,T-\delta].
\]
The Gronwall inequality for weakly singular kernels,
\cite[Lemma~7.1.1]{He81}, see also
\cite[Proposition~6]{KY18}, gives
\begin{equation}\label{eq:bound_d_delta}
d_\delta(t)
\le
C\delta t^{\beta-1},
\qquad t\in(0,T-\delta],
\end{equation}
where $C$ is independent of $\delta$. Hence, for
$\eps\le s<t\le T$, taking $\delta=t-s$ gives
\[
\nrm{w(t)-w(s)}
\le
C(t-s)s^{\beta-1}
\le
C\eps^{\beta-1}(t-s).
\]
Thus $w$ is Lipschitz continuous, and hence absolutely continuous, on
$[\eps,T]$ for every $\eps>0$. By the differentiability of
Hilbert-space-valued absolutely continuous functions, see
\cite[Sect.~1.2]{ABHN11}, $w$ is differentiable for a.a.\
$t\in(0,T)$. At every such point,
\eqref{eq:bound_d_delta} holds for all sufficiently small
$\delta>0$; dividing by $\delta$ and letting $\delta\searrow0$ gives
$\nrm{w^{\prime}(t)}\le Ct^{\beta-1}$. Moreover,
\[
w(t)-w(s)=\int_s^tw^{\prime}(r)\dr,
\qquad 0<s<t\le T.
\]
Since $t^{\beta-1}\in\Leb^1(0,T)$, we have
$w^{\prime}\in\Leb^1(0,T;H)$. Letting $s\searrow0$ in the preceding
identity and using $w(s)\to w_0$, we obtain
\[
w(t)-w_0=\int_0^tw^{\prime}(r)\dr.
\]
Thus $w$ is absolutely continuous on $\I$ and belongs to
$\Wi^{1,1}(0,T;H)$. Since $u=w+b_g$, \Cref{lem:response} gives
$u\in\Wi^{1,1}(0,T;H)$ and
\[
\nrm{u^{\prime}(t)}
\le
\nrm{w^{\prime}(t)}+\nrm{b_g^{\prime}(t)}
\le
Ct^{\beta-1}
\]
for a.a.\ $t\in(0,T)$.

\emph{Continuity of $u^{\prime}$ and regularity of $h$.}
Let $\Phi_F(t):=\Fn(t,u(t))-\Fn(0,u_0)$. For
$0\le s<t\le T$, inserting and subtracting $\Fn(t,u(s))$, and using
\ref{ass:time:FG} and the Lipschitz continuity in $z$, we obtain
\[
\nrm{\Phi_F(t)-\Phi_F(s)}
\le
L_F\nrm{u(t)-u(s)}+M(t-s)
\le
\int_s^t\bigl(L_F\nrm{u^{\prime}(r)}+M\bigr)\dr.
\]
Hence, $\Phi_F$ is absolutely continuous, although $F$ need not be
differentiable with respect to $t$ or $z$. Therefore,
$\Phi_F\in\Wi^{1,1}(0,T;H)$ and
$\nrm{\Phi_F^{\prime}(t)}
\le L_F\nrm{u^{\prime}(t)}+M$ for a.a.\ $t\in(0,T)$.
By \ref{ass:time:mu},
$\abs{\mu_c^{\prime}(t)}\le C_\mu t^{\rho-1}$, and hence
$\mu_c\in\Wi^{1,1}(0,T)$. Since
\[
Q
=
\frac{f}{\fbar}\mu_c
+
\Pf\bigl(\Phi_F+\Fn(0,u_0)+\Jop(u)\bigr),
\]
and since
$\Jop(u)^{\prime}=\Gn(\cdot,u(\cdot))\in\cIX{H}$, we have
$Q\in\Wi^{1,1}(0,T;H)$, with
\[
Q^{\prime}
=
\frac{f}{\fbar}\mu_c^{\prime}
+
\Pf\bigl(\Phi_F^{\prime}+\Gn(\cdot,u(\cdot))\bigr).
\]
Consequently,
\[
\nrm{Q^{\prime}(t)}
\le
C\bigl(
\abs{\mu_c^{\prime}(t)}
+\nrm{\Phi_F^{\prime}(t)}
+\nrm{\Gn(t,u(t))}
\bigr)
\le
C\bigl(t^{\rho-1}+L_Ft^{\beta-1}+1\bigr)
\]
for a.a.\ $t\in(0,T)$. In particular, $Q^{\prime}$ is essentially
bounded on $(\eps,T)$ for every $\eps>0$.
Since $Q-Q(0)=1*Q^{\prime}$,
\Cref{lem:K-convolution} gives
\[
\Kop*[Q-Q(0)]
=
\Kop*(1*Q^{\prime})
=
1*(\Kop*Q^{\prime}).
\]
Thus \eqref{eq:w-shifted} can be written as
\[
w(t)-w_0
=
\Sop_0(t)G_0
+
\int_0^t(\Kop*Q^{\prime})(s)\ds.
\]
Since
$\Sop_0^{\prime}=\Kop\in\Cont((0,T];\L(H))$ and
$\Kop*Q^{\prime}\in\Cont((0,T];H)$ by the same lemma,
differentiation gives
\[
w^{\prime}(t)
=
\Kop(t)G_0+(\Kop*Q^{\prime})(t),
\qquad t\in(0,T].
\]
Hence, $w\in\Cont^1((0,T];H)$ and, by \Cref{lem:response},
$u=w+b_g\in\Cont^1((0,T];H)$.
By \eqref{eq:h-formula},
\[
h^{\prime}
=
\frac{1}{\fbar}
\left(
\mu_c^{\prime}+\gamma_g^{\prime}
-\ip{\Phi_F^{\prime}}{1}
-\ip{\Gn(\cdot,u(\cdot))}{1}
\right).
\]
Since $\gamma_g\in\Cont^2\I$ by \eqref{eq:lift}, we obtain
\[
\abs{h^{\prime}(t)}
\le
C\bigl(t^{\rho-1}+L_Ft^{\beta-1}+1\bigr)
\le
C\bigl(t^{\rho-1}+t^{\beta-1}\bigr)
\]
for a.a.\ $t\in(0,T)$. If $F$ is independent of $z$, then the
estimate for $\Phi_F^{\prime}$ contains no contribution from
$u^{\prime}$, and
$\abs{h^{\prime}(t)}\le C(t^{\rho-1}+1)$. In either case,
$h^{\prime}\in\Leb^1(0,T)$, and hence
$h\in\Wi^{1,1}(0,T)$.

\emph{Initial expansion.}
From the definition of $Q$ in \eqref{eq:w-mild} and
$\Jop(u)(0)=0$, we have
\[
Q(s)-Q(0)
=
\frac{f}{\fbar}\bigl[\mu_c(s)-\mu_c(0)\bigr]
+
\Pf\bigl[
\Fn(s,u(s))-\Fn(0,u_0)+\Jop(u)(s)
\bigr].
\]
By \ref{ass:time:mu},
$\abs{\mu_c(s)-\mu_c(0)}\le Cs^\rho$. Moreover, inserting and
subtracting $\Fn(s,u_0)$, and using \ref{ass:time:FG}, the Lipschitz
continuity in $z$, and $\nrm{u(s)-u_0}\le Cs^\beta$, gives
\[
\nrm{\Fn(s,u(s))-\Fn(0,u_0)}
\le
L_F\nrm{u(s)-u_0}+Ms
\le
C(s^\beta+s).
\]
The boundedness of $\Gn(\cdot,u(\cdot))$ also gives
$\nrm{\Jop(u)(s)}\le Cs$. Since
$s\le T^{1-\beta}s^\beta$, it follows that
\[
\nrm{Q(s)-Q(0)}
\le
C(s^\rho+s^\beta).
\]
Therefore,
\[
\nrm{\int_0^t
\Kop(t-s)\bigl[Q(s)-Q(0)\bigr]\ds}
\le
C\int_0^t(t-s)^{\beta-1}(s^\rho+s^\beta)\ds
\le
C\bigl(t^{\beta+\rho}+t^{2\beta}\bigr)
=
\oo{t^\beta}.
\]
Moreover,
$t^{-\beta}\Sop_0(t)G_0
\to G_0/\Gamma(1+\beta)$ in $H$. Hence,
\eqref{eq:w-shifted} gives
\[
w(t)-w_0
=
\frac{t^\beta}{\Gamma(1+\beta)}G_0
+
\oo{t^\beta}.
\]
Since $u(t)-u_0=[w(t)-w_0]+S_g(t)$, the preceding expansion and
\eqref{eq:response-bounds}, together with
$\mathfrak G_0=G_0+p_g(0)$, prove the expansion in
\eqref{eq:u-regularity}.
\end{proof}

In particular, the bounds $\nrm{\pdt^lu(t)}\le C(1+t^{\beta-l})$, $l=0,1$, hold under \Cref{ass:time} and the compatibility $w_0\in D(A)$ at the boundary; pointwise versions of these bounds for $l=0,1,2$ were assumed in the graded-mesh analysis of \cite[Theorem~3]{HV22}. For linear problems, such bounds follow from the Mittag-Leffler representation of the solution \cite{SY11,McL10}; for semilinear and quasilinear problems, see \cite{JLZ18,AK19,JQWZ25}, while in numerical analysis they are often assumed, see e.g.\ \cite{Pl22,PT24,LFP25}. The leading term $t^\beta\mathfrak G_0/\Gamma(1+\beta)$ vanishes if and only if \eqref{eq:pde} holds at $t=0$, cf.\ \cite{St16}.


\subsection{Initial behaviour of the source}
\label{subsec:source-layer}


If $F$ depends on $z$, the term
$-\ip{\Fn(t,u(t))}{1}/\fbar$ in \eqref{eq:h-formula} inherits the
initial layer of the state, whereas the memory term $\Jop(u)$ is of
lower order near $t=0$.

\begin{corollary}\label{cor:source-layer}
Let the assumptions of \Cref{thm:regularity} hold, and suppose that
$F(0,\X,\cdot)\in\Cont^1(\R)$ for a.a.\ $\X\in\domain$, where
$\partial_zF(0,\cdot,\cdot)$ is measurable in $\X$ and continuous in
$z$. By \ref{ass:data:FG},
$\abs{\partial_zF(0,\X,z)}\le L_F$. Then, as $t\searrow0$,
\begin{equation}\label{eq:source-layer}
h(t)
=
h_0
+
\frac{\mu_c(t)-\mu_c(0)+\gamma_g(t)-\gamma_g(0)}{\fbar}
-
\frac{t^\beta}{\fbar\,\Gamma(1+\beta)}
\ip{\partial_zF(0,\cdot,u_0)\,\mathfrak G_0}{1}
+
\oo{t^\beta}.
\end{equation}
In particular, if
$\mu_c(t)-\mu_c(0)+\gamma_g(t)-\gamma_g(0)=\oo{t^\beta}$, then
\[
\lim_{t\searrow0}\frac{h(t)-h_0}{t^\beta}
=
-\frac{
\ip{\partial_zF(0,\cdot,u_0)\,\mathfrak G_0}{1}
}{
\fbar\,\Gamma(1+\beta)
}.
\]
\end{corollary}

\begin{proof}
By \eqref{eq:h-formula} and \eqref{eq:h0},
\[
\fbar\big(h(t)-h_0\big)=\mu_c(t)-\mu_c(0)+\gamma_g(t)-\gamma_g(0)-\ip{\Fn(t,u(t))-\Fn(0,u_0)}{1}-\ip{\Jop(u)(t)}{1}.
\]
Fix $R>0$ with $\nrm{u(t)}\le R$ for all $t\in\I$. Inserting and subtracting
$\Fn(0,u(t))$, and using \ref{ass:time:FG}, we obtain
\[
\nrm{\Fn(t,u(t))-\Fn(0,u(t))}
\le M_Rt.
\]
Moreover, the boundedness of $\Gn(\cdot,u(\cdot))$ gives
$\nrm{\Jop(u)(t)}\le Ct$. Since $0<\beta<1$, both terms are
$\oo{t^\beta}$.
For the remaining state increment, the fundamental theorem of calculus
in the scalar variable gives
\[
F(0,\X,u(t,\X))-F(0,\X,u_0(\X))
=
a(t,\X)\bigl(u(t,\X)-u_0(\X)\bigr),
\]
where
\[
a(t,\X)
:=
\int_0^1
\partial_zF\bigl(
0,\X,u_0(\X)+s\bigl(u(t,\X)-u_0(\X)\bigr)
\bigr)\ds,
\qquad
\abs{a(t,\X)}\le L_F.
\]
By \Cref{thm:regularity},
\[
\zeta(t):=t^{-\beta}\bigl(u(t)-u_0\bigr)
\longrightarrow
\zeta_0:=\frac{\mathfrak G_0}{\Gamma(1+\beta)}
\quad\text{in }H.
\]
Let $t_n\searrow0$. After passing to a subsequence, still denoted by
$t_n$, we have $u(t_n)\to u_0$ a.e.\ in $\domain$. The continuity of
$\partial_zF(0,\X,\cdot)$ and dominated convergence in the integral
defining $a(t_n,\cdot)$ then give
\[
a(t_n,\cdot)\longrightarrow
a_0:=\partial_zF(0,\cdot,u_0)
\quad\text{a.e.\ in }\domain.
\]
Consequently,
\[
\nrm{a(t_n,\cdot)\zeta(t_n)-a_0\zeta_0}_{\lp{1}}
\le
L_F\meas{\domain}^{1/2}\nrm{\zeta(t_n)-\zeta_0}
+
\nrm{(a(t_n,\cdot)-a_0)\zeta_0}_{\lp{1}}
\longrightarrow0,
\]
where the second term tends to zero by dominated convergence, since
$\abs{a(t_n,\cdot)-a_0}\abs{\zeta_0}\le2L_F\abs{\zeta_0}\in\lp{1}$. As every sequence
$t_n\searrow0$ admits such a subsequence, it follows that
\[
\ip{\Fn(0,u(t))-\Fn(0,u_0)}{1}
=
t^\beta\ip{a(t,\cdot)\zeta(t)}{1}
= 
t^\beta\ip{a_0\zeta_0}{1}+\oo{t^\beta}.
\]
Substitution into the preceding identity for $h(t)-h_0$ proves
\eqref{eq:source-layer}.
\end{proof}

If $F$ is independent of $z$, then $\partial_zF(0,\cdot,u_0)=0$, so the $t^\beta$-term in \eqref{eq:source-layer} vanishes, and up to $\oo{t^\beta}$, the increment $h(t)-h_0$ is determined by $\mu_c$ and $\gamma_g$ alone.

\subsection{Fluxes with a power-type singularity}\label{subsec:singular-flux}

\Cref{ass:lift} requires a flux that is twice continuously differentiable in time. A manufactured solution such as $u(t,x)=t^\gamma\sin x$ on $(0,1)$, however, has the flux $t^\gamma$ at $x=0$ and $-t^\gamma\cos1$ at $x=1$. Such fluxes can be included explicitly.

\begin{lemma}\label{lem:singular-flux}
Let $g=g_r+t^\gamma g_1$ with $\gamma\ge\beta$, where $g_r$ satisfies \Cref{ass:lift} with a lift $\ell_r$, and $g_1\in\Hi^{1/2}(\partial\domain)$. Let $\ell_1\in\hk{2}$ be the solution of \eqref{eq:lift} with the time-independent flux $g_1$, let $\gamma_1:=\scalk{g_1}{1}{\partial\domain}$, $z_1:=\frac{f}{\fbar}\gamma_1-\frac{\gamma_1}{\meas{\domain}}\,1-c\,\ell_1$ and $c_\gamma:=\Gamma(1+\gamma)/\Gamma(1+\gamma-\beta)$, and let
\begin{equation}\label{eq:singular-flux}
b_g(t):=b_{g_r}(t)+t^\gamma\ell_1+\Sop_\gamma(t)z_1-c_\gamma\Sop_{\gamma-\beta}(t)\ell_1,
\end{equation}
where $b_{g_r}$ is the response of \Cref{lem:response} to $g_r$. Then the assertions of \Cref{lem:response} hold for $b_g$, with $b_0:=\ell_r(0)$, $\ell:=\ell_r+t^\gamma\ell_1$, and with $p_{g_r}(0)$ in place of $p_g(0)$ in the expansion of $S_g$. Consequently, \Cref{thm:regularity} and \Cref{cor:source-layer} hold for the flux $g$, with $\mathfrak G_0:=G_0+p_{g_r}(0)$ and, if $F$ does not depend on $z$, with the additional term $t^{\gamma-1}$ in the bound for $h^{\prime}$ in \Cref{thm:regularity}.
\end{lemma}

The proof is given in Appendix~\ref{app:further}.

\section{The source at the first time level}
\label{sec:first-node}

By \Cref{lem:elimination}, the source is determined by $\mu=\Dcap m$, and numerical schemes for \eqref{eq:pde}--\eqref{eq:measurement} often compute it from a discrete Caputo derivative of the measurement, see e.g.\ \cite{SS16,HV22}. Consider a scheme that computes the source at the first time level by
\begin{equation}\label{eq:first-node-scheme}
h^1:=\frac{(\mathcal D_\tau m)^1+c\,m(t_1)+\gamma_g(t_1)-\ip{\mathcal N^1}{1}}{\fbar},\qquad(\mathcal D_\tau m)^1:=\kappa\,t_1^{-\beta}\big(m(t_1)-m_0\big),
\end{equation}
cf.\ \eqref{eq:h-formula}, where $\kappa>0$ is a constant and $\mathcal N^1\in H$ approximates $\Nop(u)(t_1)$ (note that the reconstruction uses only its integral $\ip{\mathcal N^1}{1}$). On every mesh, the L1 formula, i.e.\ the Caputo derivative of the piecewise linear interpolant \cite{St22}, has this form at $t_1$ with $\kappa=1/\Gamma(2-\beta)$, and the convolution quadrature of \cite[(14), (20)]{HV22} on a uniform mesh with $\kappa=1/\Gamma(1-\beta)$; both are used in \cite{HV22}.

\begin{theorem}\label{thm:first-node}
Let \Cref{ass:data} hold, let $\{u,h\}$ be the solution of \Cref{thm:wellposed}, and let $h^1$ be given by \eqref{eq:first-node-scheme} with $\ip{\mathcal N^1-\Nop(u)(t_1)}{1}\to0$ as $t_1\to0$. Then
\begin{equation}\label{eq:first-node}
h^1-h(t_1)=\frac{\mu_0}{\fbar}\Big(\frac{\kappa}{\Gamma(1+\beta)}-1\Big)+\oo{1}\qquad(t_1\searrow0).
\end{equation}
For $\kappa=1/\Gamma(2-\beta)$ and $\kappa=1/\Gamma(1-\beta)$, the factor $\kappa/\Gamma(1+\beta)-1$ equals $\frac{\sin(\pi\beta)}{\pi\beta(1-\beta)}-1>0$ and $\frac{\sin(\pi\beta)}{\pi\beta}-1<0$, respectively, for every $\beta\in(0,1)$. Hence, if $\mu_0\ne0$, the error of the source at $t_1$ does not tend to zero along any family of meshes with $t_1\to0$.
\end{theorem}

\begin{proof}
Since $\mu\in\Cont\I$, we have
\[ 
m(t)-m_0 = I_t^\beta\mu(t) = \mu_0g_{1+\beta}(t) + I_t^\beta(\mu-\mu_0)(t) = \frac{\mu_0}{\Gamma(1+\beta)}t^\beta+\oo{t^\beta},
\] 
where the last term is $\oo{t^\beta}$ by the continuity of $\mu$ at $t=0$. Hence, 
\[
(\mathcal D_\tau m)^1=\kappa\mu_0/\Gamma(1+\beta)+\oo{1}.
\]
On the other hand, \eqref{eq:h-formula} gives
\[
\fbar h(t_1)
=
\mu(t_1)+cm(t_1)+\gamma_g(t_1)
-\ip{\Nop(u)(t_1)}{1}.
\]
Subtracting this identity from \eqref{eq:first-node-scheme}, we obtain
\[
\fbar\bigl(h^1-h(t_1)\bigr)
=
(\mathcal D_\tau m)^1-\mu(t_1)
-\ip{\mathcal N^1-\Nop(u)(t_1)}{1}.
\]
Since $\mu(t_1)=\mu_0+\oo{1}$ and
$\ip{\mathcal N^1-\Nop(u)(t_1)}{1}=\oo{1}$, it follows that
\[
h^1-h(t_1)
=
\frac{\mu_0}{\fbar}
\left(
\frac{\kappa}{\Gamma(1+\beta)}-1
\right)
+\oo{1},
\]
which proves \eqref{eq:first-node}. Finally, $\Gamma(1+\beta)\Gamma(1-\beta)=\pi\beta/\sin(\pi\beta)$ and $\Gamma(1+\beta)\Gamma(2-\beta)=\pi\beta(1-\beta)/\sin(\pi\beta)$, and the signs follow from $\pi\beta(1-\beta)<\sin(\pi\beta)<\pi\beta$ for $\beta\in(0,1)$, see \Cref{lem:sine} in Appendix~\ref{app:further}.
\end{proof}

\Cref{thm:first-node} requires only \Cref{ass:data}: neither compatibility conditions nor the regularity of \Cref{sec:layer} are needed, and only $\ip{\mathcal N^1}{1}$ has to converge, which holds, e.g., if $\nrm{\mathcal N^1-\Nop(u)(t_1)}\to0$.

The nonvanishing error in \Cref{thm:first-node} is caused by the
leading term $\mu_0t^\beta/\Gamma(1+\beta)$ in the expansion of
$m-m_0$. To place this observation in a more general setting, let
\[
(\delta_\tau^\beta z)^1
:=
\frac{t_1^{-\beta}}{\Gamma(2-\beta)}
\bigl(z(t_1)-z(0)\bigr)
\]
denote the L1 formula at the first node $t_1>0$ of an arbitrary mesh.
The following result describes its error for powers of $t$.

\begin{lemma}\label{lem:L1-power}
Let $\sigma>0$ and $z(t):=t^\sigma$. Then
\begin{equation}\label{eq:first-node-power}
(\delta_\tau^\beta z)^1-\Dcap z(t_1)
=
c_{\sigma,\beta}\,t_1^{\sigma-\beta},
\qquad
c_{\sigma,\beta}
:=
\frac{1}{\Gamma(2-\beta)}
-
\frac{\Gamma(1+\sigma)}{\Gamma(1+\sigma-\beta)}.
\end{equation}
Moreover, $c_{\sigma,\beta}>0$ for $\sigma<1$,
$c_{1,\beta}=0$, and $c_{\sigma,\beta}<0$ for $\sigma>1$.
\end{lemma}

\begin{proof}
At $t_1$, the L1 formula gives $(\delta_\tau^\beta z)^1=\frac{t_1^{\sigma-\beta}}{\Gamma(2-\beta)}$,
whereas, by \eqref{eq:powers}, $\Dcap z(t_1)
=\frac{\Gamma(1+\sigma)}
{\Gamma(1+\sigma-\beta)}
t_1^{\sigma-\beta}$.
This proves \eqref{eq:first-node-power}. To determine the sign of $c_{\sigma,\beta}$, consider $R(\sigma):= \frac{\Gamma(1+\sigma)}{\Gamma(1+\sigma-\beta)}$. Its logarithm satisfies \[ \frac{\didiff}{\didiff\sigma}\log R(\sigma) = \psi(1+\sigma)-\psi(1+\sigma-\beta)>0, \] because the digamma function $\psi=\Gamma^{\prime}/\Gamma$ is strictly increasing. Hence, $\sigma\mapsto c_{\sigma,\beta}$ is strictly decreasing in $\sigma$, and $c_{1,\beta}=0$ since $\Gamma(2)=1$.
\end{proof}

Thus, for $\sigma\ne1$, the first-node error for $t^\sigma$ is of
exact order $t_1^{\sigma-\beta}$. In particular, its magnitude
diverges if $\sigma<\beta$, remains of order one if $\sigma=\beta$,
and tends to zero if $\sigma>\beta$. The case relevant to
\Cref{thm:first-node} is $\sigma=\beta$: for the leading term
$\mu_0t^\beta/\Gamma(1+\beta)$ of $m-m_0$, the error of the L1 formula is independent of $t_1$, and for the full measurement it tends to the same nonzero value if $\mu_0\ne0$; this value, divided by $\fbar$, is the limit \eqref{eq:first-node} for $\kappa=1/\Gamma(2-\beta)$. This explains why
the first-node error persists even when the temporal mesh is refined.

For the state, stable schemes such as the L1 schemes analysed in
\cite{SOG17,LLZ18} damp the corresponding local truncation error. The
source, in contrast, is reconstructed directly from the discrete
Caputo derivative and therefore retains this error. On graded meshes, $t_1\to0$ rapidly, so the deviation is confined to an increasingly short initial interval. Nevertheless, the nonvanishing first-node error prevents convergence of the reconstructed source in the maximum norm.

\Cref{thm:first-node} also accounts for the deviations near $t=0$ observed in the
reconstructed sources of \cite{HV22}. In the test problems with
$u(t,x)=(t^3+t^\beta)\sin x$ on $(0,1)$ and $f(x)=\sin x$, one has
\[
m(t)=(1-\cos1)(t^3+t^\beta),
\qquad
\fbar=1-\cos1,
\qquad
\frac{\mu_0}{\fbar}=\Gamma(1+\beta).
\]
Consequently, \Cref{thm:first-node} gives the limiting error 
$\frac{\mu_0}{\fbar}
\left(
\frac{\kappa}{\Gamma(1+\beta)}-1
\right)
=
\kappa-\Gamma(1+\beta)$.
Thus the limits \eqref{eq:first-node} for the convolution quadrature
and the L1 formula are, respectively,
\[
\frac{1}{\Gamma(1-\beta)}-\Gamma(1+\beta)<0
\qquad\text{and}\qquad
\frac{1}{\Gamma(2-\beta)}-\Gamma(1+\beta)>0 .
\]
For $\beta=0.5$, these values are approximately $-0.3220$ and $0.2422$.
\Cref{tab:first-node} reports the errors obtained with our
re-implementation of the two schemes of \cite{HV22}, for the
convolution quadrature on uniform meshes and for the L1 formula on
uniform and on graded meshes, using $T=\frac12$, $c=1$, $F=0$,
$G(t,x,z)=-tz$, linear finite elements on $100$ spatial intervals and
$N$ time steps, i.e.\ $t_k=kT/N$ or $t_k=T(k/N)^{(2-\beta)/\beta}$,
$k=0,\dots,N$. The errors remain essentially unchanged when $N$ is
increased from $50$ to $3200$, also on the graded meshes, where $t_1$
is as small as $1.4\cdot10^{-32}$; for $N=3200$, they agree with the
limits to five decimal places, including the signs.

\begin{table}[ht]
\centering\small
\caption{Test problems of \cite{HV22} with $\gamma=\beta$, exact data: error $h^1-h(t_1)$ of the source at the first time level for the convolution quadrature (CQ) of \cite{HV22} on uniform meshes and for the L1 formula on uniform and on graded meshes $t_k=T(k/N)^{(2-\beta)/\beta}$, and the limit \eqref{eq:first-node}. For $N=3200$, the first node of the graded mesh is $t_1=2.8\cdot10^{-6}$, $1.5\cdot10^{-11}$ and $1.4\cdot10^{-32}$ for $\beta=0.8$, $0.5$ and $0.2$.}\label{tab:first-node}
\begin{tabular}{@{}cl rrr@{}}
\toprule
$\beta$ & scheme & $N=50$ & $N=3200$ & limit \eqref{eq:first-node}\\
\midrule
0.2 & CQ, uniform & $-0.05925$ & $-0.05923$ & $-0.05923$\\
 & L1, uniform & $0.15548$ & $0.15550$ & $0.15550$\\
 & L1, graded & $0.15550$ & $0.15550$ & $0.15550$\\
\addlinespace
0.5 & CQ, uniform & $-0.32205$ & $-0.32204$ & $-0.32204$\\
 & L1, uniform & $0.24214$ & $0.24215$ & $0.24215$\\
 & L1, graded & $0.24215$ & $0.24215$ & $0.24215$\\
\addlinespace
0.8 & CQ, uniform & $-0.71365$ & $-0.71356$ & $-0.71356$\\
 & L1, uniform & $0.15768$ & $0.15774$ & $0.15774$\\
 & L1, graded & $0.15774$ & $0.15774$ & $0.15774$\\
\bottomrule
\end{tabular}
\end{table}

\section{Conclusions}
\label{sec:conclusions}

We have proved the well-posedness of the recovery of a time-dependent source amplitude from an integral measurement for a nonlinear subdiffusion equation with an instantaneous and a memory nonlinearity and an inhomogeneous Neumann condition, for $u_0\in\lp{2}$, without compatibility conditions and without a time integral in front of the instantaneous nonlinearity. If the initial value is compatible with the flux at the boundary, the state has the initial layer $t^\beta\mathfrak G_0/\Gamma(1+\beta)$, where $\mathfrak G_0$ is the defect of the equation at $t=0$, whose integral over $\domain$ is $\Dcap m(0)$, and if $F$ depends on $u$, the source contains an additional $t^\beta$ contribution with an explicit coefficient. If $\Dcap m(0)\ne0$, schemes that compute $h$ from a discrete Caputo derivative of $m$ have an error at the first time level that tends to an explicit nonzero constant as $t_1\to0$, on uniform and on graded meshes. The removal of this error will be the subject of forthcoming work. The extension to time-dependent coefficients, which are admitted in \cite{SS16,HV22}, is also left for future work.

\FloatBarrier

\appendix

\section{Properties of the solution operators}\label{app:operators}

For $\gamma\in\R$ and $x\ge0$, we recall the following properties of the Mittag-Leffler functions, see e.g.\ \cite{Pod99,GKMR20}:
\begin{enumerate}[label=(ML\arabic*),ref=\textup{(ML\arabic*)},leftmargin=3.2em]
\item\label{ML:cm} for $\gamma\ge\beta$, the function $x\mapsto E_{\beta,\gamma}(-x)$ is completely monotone; in particular, $0<E_{\beta,\gamma}(-x)\le1/\Gamma(\gamma)$;
\item\label{ML:decay} for every $\gamma\in\R$, $\abs{E_{\beta,\gamma}(-x)}\le C_{\beta,\gamma}/(1+x)$;
\item\label{ML:derivative} $\frac{\didiff}{\dt}\big[t^{\gamma-1}E_{\beta,\gamma}(-\lambda t^\beta)\big]=t^{\gamma-2}E_{\beta,\gamma-1}(-\lambda t^\beta)$ for $t>0$ and $\lambda\ge0$.
\end{enumerate}

\begin{lemma}\label{lem:operators}
Let $a>-1$ and $t\in(0,T]$.
\begin{enumerate}[label=(\roman*),ref=\textup{(\roman*)},leftmargin=2.2em]
\item\label{lem:operators:a} The operators $\Eop(t)$, $\Kop(t)$ and $\Sop_a(t)$ are self-adjoint in $H$, $\Sop_a(t)$ maps $H$ into $D(A)$, and
\[
\begin{gathered}
\nrm{\Eop(t)}_{\L(H)}\le1,\qquad \nrm{\Kop(t)}_{\L(H)}\le g_\beta(t),\\
\nrm{\Sop_a(t)}_{\L(H)}\le\frac{\Gamma(a+1)\,t^{a+\beta}}{\Gamma(a+\beta+1)},\qquad \nrm{A\Sop_a(t)}_{\L(H)}\le Ct^a .
\end{gathered}
\]
The family $\Eop$ is strongly continuous on $\I$.
\item\label{lem:operators:b} Let $\theta\in[0,1]$. Then $\Kop(t)$ and $\Sop_a(t)$ extend to bounded operators from $\DA{-\theta}$ into $H$, $t\mapsto\Kop(t)$ is continuously differentiable on $(0,T]$ in the norm of $\L(\DA{-\theta},H)$, and
\[
\begin{gathered}
\nrm{\Kop(t)}_{\L(\DA{-\theta},H)}\le Ct^{(1-\theta)\beta-1},\qquad \nrm{\Kop^{\prime}(t)}_{\L(\DA{-\theta},H)}\le Ct^{(1-\theta)\beta-2},\\
\nrm{\Sop_a(t)}_{\L(\DA{-\theta},H)}\le Ct^{a+(1-\theta)\beta}.
\end{gathered}
\]
In particular, $\nrm{\Kop(t)}_{\L(V^*,H)}\le Ct^{\beta/2-1}$.
\item\label{lem:operators:c} $\Eop(t)1=E_{\beta,1}(-ct^\beta)1$, $\Kop(t)1=k_c(t)1$ and $\Sop_a(t)1=s_{a,c}(t)1$, with $k_c$ and $s_{a,c}$ from \eqref{eq:kc}. Consequently, $\ip{\Kop(t)\psi}{1}=k_c(t)\dual{\psi}{1}$ for $\psi\in V^*$ and $\ip{\Sop_a(t)z}{1}=s_{a,c}(t)\ip{z}{1}$ for $z\in H$.
\item\label{lem:operators:d} $\Sop_a(t)z=\int_0^t\Kop(t-s)s^az\ds$ for $z\in\DA{-\theta}$ with $\theta\in[0,1)$. In particular, $\Sop_0(t)=\int_0^t\Kop(s)\ds$ on $H$, and $\Eop(t)v-v=-\Sop_0(t)Av$ for $v\in H$, where $A\colon H\to\DA{-1}$ and $\Sop_0(t)\colon\DA{-1}\to H$ are understood in the spectral scale, see \ref{lem:operators:b}; for $v\in D(A)$, this is the usual identity. For the constant mode, $s_{a,c}(t)=\int_0^tk_c(t-s)s^a\ds$ and $c\,s_{0,c}(t)=1-E_{\beta,1}(-ct^\beta)$.
\item\label{lem:operators:e} Let $v\in H$, $\theta\in[0,1)$ and $\psi\in\Leb^\infty(0,T;H)+\cIX{\DA{-\theta}}$. Then $y(t):=\Eop(t)v+(\Kop*\psi)(t)$ defines a function $y\in\cIX{H}$, and for every $j\ge0$, the coefficient $y_j(t):=\ip{y(t)}{\vphi_j}$ satisfies $g_{1-\beta}*(y_j-v_j)\in\Wi^{1,1}(0,T)$, $\big(g_{1-\beta}*(y_j-v_j)\big)(0)=0$ and
\[
\pdt\big[g_{1-\beta}*(y_j-v_j)\big]+\lambda_jy_j=\psi_j\qquad\text{a.e.\ in }(0,T),
\]
where $\psi_j(t):=\dual{\psi(t)}{\vphi_j}_{-\theta,\theta}$.
\end{enumerate}
\end{lemma}

\begin{proof}[Proof of \Cref{lem:operators}]
All operators in the lemma are defined by spectral calculus: a function $\varrho\colon[0,\infty)\to\R$ acts by $v\mapsto\sum_j\varrho(\lambda_j)v_j\vphi_j$. If $\varrho$ is bounded, this is a bounded self-adjoint operator on $H$ with norm $\sup_j\abs{\varrho(\lambda_j)}$. Moreover, for $\theta\ge0$ and $\psi\in\DA{-\theta}$ with coefficients $\psi_j$,
\begin{equation}\label{eq:app-multiplier}
\Big\|\sum_j\varrho(\lambda_j)\psi_j\vphi_j\Big\|^2=\sum_j\abs{\varrho(\lambda_j)}^2\abs{\psi_j}^2\le\Big(\sup_{\lambda\ge0}(1+\lambda)^\theta\abs{\varrho(\lambda)}\Big)^2\sum_j(1+\lambda_j)^{-2\theta}\abs{\psi_j}^2,
\end{equation}
where the last sum is $\nrm{\psi}_{-\theta}^2$. Hence, the operator extends to a bounded operator from $\DA{-\theta}$ into $H$ if the supremum is finite. We use this for $\lambda\ge0$ and the functions
\[
e_\lambda(t):=E_{\beta,1}(-\lambda t^\beta),\qquad k_\lambda(t):=t^{\beta-1}E_{\beta,\beta}(-\lambda t^\beta),\qquad s_{a,\lambda}(t):=\Gamma(a+1)\,t^{a+\beta}E_{\beta,a+\beta+1}(-\lambda t^\beta),
\]
so that $\Eop(t)$, $\Kop(t)$ and $\Sop_a(t)$ correspond to $\varrho(\lambda)=e_\lambda(t)$, $k_\lambda(t)$ and $s_{a,\lambda}(t)$. Inserting the power series of the Mittag-Leffler functions, we obtain, for $\lambda\ge0$ and $t>0$,
\begin{equation}\label{eq:app-series}
\begin{gathered}
e_\lambda(t)=\sum_{n\ge0}(-\lambda)^ng_{n\beta+1}(t),\qquad k_\lambda(t)=\sum_{n\ge0}(-\lambda)^ng_{(n+1)\beta}(t),\\
s_{a,\lambda}(t)=\Gamma(a+1)\sum_{n\ge0}(-\lambda)^ng_{(n+1)\beta+a+1}(t).
\end{gathered}
\end{equation}
For fixed $\lambda\ge0$, the partial sums of the series for $k_\lambda$ are bounded in absolute value by $t^{\beta-1}E_{\beta,\beta}(\lambda t^\beta)\le C_\lambda g_\beta(t)$, $t\in(0,T]$, with $C_\lambda:=\Gamma(\beta)E_{\beta,\beta}(\lambda T^\beta)$. Hence, by dominated convergence, this series can be convolved term by term with a function $\phi\in\Leb^1(0,T)$ at every $t\in(0,T]$ with $(g_\beta*\abs{\phi})(t)<\infty$.

\emph{Part \ref{lem:operators:a}.} By \ref{ML:cm} with $\gamma=1$, $\gamma=\beta$ and $\gamma=a+\beta+1>\beta$, we have, for all $\lambda\ge0$,
\[
0<e_\lambda(t)\le1,\qquad 0<k_\lambda(t)\le\frac{t^{\beta-1}}{\Gamma(\beta)}=g_\beta(t),\qquad 0<s_{a,\lambda}(t)\le\frac{\Gamma(a+1)\,t^{a+\beta}}{\Gamma(a+\beta+1)},
\]
which gives the three norm bounds. By \ref{ML:decay} with $x=\lambda t^\beta$,
\[
\lambda\,s_{a,\lambda}(t)=\Gamma(a+1)\,t^a\,\lambda t^\beta E_{\beta,a+\beta+1}(-\lambda t^\beta)\le\Gamma(a+1)\,C_{\beta,a+\beta+1}\,t^a\sup_{x\ge0}\frac{x}{1+x}\le Ct^a .
\]
Hence, $\sum_j\lambda_j^2\abs{s_{a,\lambda_j}(t)v_j}^2\le C^2t^{2a}\nrm{v}^2$ for $v\in H$, i.e.\ $\Sop_a(t)v\in D(A)$ and $\nrm{A\Sop_a(t)}_{\L(H)}\le Ct^a$. Finally, $e_\lambda(0)=1$, so that $\Eop(0)=I$ is consistent with the spectral definition, and for $v\in H$ and $s,t\in\I$,
\[
\nrm{\Eop(t)v-\Eop(s)v}^2=\sum_j\abs{e_{\lambda_j}(t)-e_{\lambda_j}(s)}^2\abs{v_j}^2 .
\]
Each term tends to zero as $s\to t$ and is bounded by $4\abs{v_j}^2$, so that dominated convergence for series gives the strong continuity of $\Eop$.

\emph{Part \ref{lem:operators:b}.} Let $\theta\in[0,1]$. Since $(1+\lambda)^\theta\le1+\lambda^\theta$ and $x^\theta\le1+x$ for $\lambda,x\ge0$, we obtain, with $x=\lambda t^\beta$,
\begin{equation}\label{eq:app-sup}
\sup_{\lambda\ge0}\frac{(1+\lambda)^\theta}{1+\lambda t^\beta}\le1+t^{-\theta\beta}\sup_{x\ge0}\frac{x^\theta}{1+x}\le1+t^{-\theta\beta}\le\big(1+T^{\theta\beta}\big)\,t^{-\theta\beta}.
\end{equation}
Applying \ref{ML:derivative} successively with $\gamma=\beta$ and $\gamma=\beta-1$, we obtain $k_\lambda^{\prime}(t)=t^{\beta-2}E_{\beta,\beta-1}(-\lambda t^\beta)$ and $k_\lambda^{\prime\prime}(t)=t^{\beta-3}E_{\beta,\beta-2}(-\lambda t^\beta)$, and \ref{ML:decay} gives
\[
\abs{k_\lambda^{(l)}(t)}\le\frac{Ct^{\beta-1-l}}{1+\lambda t^\beta},\quad l=0,1,2,\qquad \abs{s_{a,\lambda}(t)}\le\frac{Ct^{a+\beta}}{1+\lambda t^\beta}.
\]
Together with \eqref{eq:app-sup}, this yields
\begin{equation}\label{eq:app-kbounds}
\sup_{\lambda\ge0}(1+\lambda)^\theta\abs{k_\lambda^{(l)}(t)}\le Ct^{(1-\theta)\beta-1-l},\quad l=0,1,2,\qquad \sup_{\lambda\ge0}(1+\lambda)^\theta\abs{s_{a,\lambda}(t)}\le Ct^{a+(1-\theta)\beta}.
\end{equation}
By \eqref{eq:app-multiplier}, $\Kop(t)$ and $\Sop_a(t)$ extend to bounded operators from $\DA{-\theta}$ into $H$ with the stated bounds. Let $\Kop^{\prime}(t)$ be the operator with the function $k_\lambda^{\prime}(t)$, and let $0<s<t\le T$. Since $r\mapsto r^{\beta-3}/(1+\lambda r^\beta)$ is decreasing, Taylor's formula and the bound for $k_\lambda^{\prime\prime}$ on $[s,t]$ give
\begin{gather*}
\abs{k_\lambda(t)-k_\lambda(s)-(t-s)k_\lambda^{\prime}(s)}+\abs{k_\lambda(s)-k_\lambda(t)-(s-t)k_\lambda^{\prime}(t)}\le\frac{C(t-s)^2s^{\beta-3}}{1+\lambda s^\beta},\\
\abs{k_\lambda^{\prime}(t)-k_\lambda^{\prime}(s)}\le\frac{C(t-s)s^{\beta-3}}{1+\lambda s^\beta}.
\end{gather*}
By \eqref{eq:app-sup} and \eqref{eq:app-multiplier}, the corresponding operator norms in $\L(\DA{-\theta},H)$ are at most $C(t-s)^2s^{(1-\theta)\beta-3}$ and $C(t-s)s^{(1-\theta)\beta-3}$. Dividing the first estimate by $t-s$ and letting $t\searrow s$ or $s\nearrow t$, we see that $\Kop$ is differentiable on $(0,T]$ in the norm of $\L(\DA{-\theta},H)$, with derivative $\Kop^{\prime}$; by the second estimate, $\Kop^{\prime}$ is continuous on $(0,T]$ in this norm. The bound for $\Kop^{\prime}(t)$ follows from \eqref{eq:app-kbounds} with $l=1$. Since $\DA{-1/2}=V^*$ with equivalent norms, the case $\theta=\frac12$ gives $\nrm{\Kop(t)}_{\L(V^*,H)}\le Ct^{\beta/2-1}$.

\emph{Part \ref{lem:operators:c}.} Since $\lambda_0=c$ and $1=\meas{\domain}^{1/2}\vphi_0$, the definitions give $\Kop(t)1=\meas{\domain}^{1/2}k_c(t)\vphi_0=k_c(t)1$, and similarly $\Eop(t)1=E_{\beta,1}(-ct^\beta)1$ and $\Sop_a(t)1=s_{a,c}(t)1$. For $\psi\in V^*$, the coefficient of $\Kop(t)\psi$ with respect to $\vphi_0$ is $k_c(t)\psi_0$ with $\psi_0=\dual{\psi}{\vphi_0}$, so that
\[
\ip{\Kop(t)\psi}{1}=\meas{\domain}^{1/2}k_c(t)\psi_0=k_c(t)\dual{\psi}{1};
\]
the identity for $\Sop_a(t)z$, $z\in H$, follows in the same way.

\emph{Part \ref{lem:operators:d}.} Let $z\in\DA{-\theta}$ with $\theta\in[0,1)$. By \ref{lem:operators:b}, $s\mapsto\Kop(t-s)s^az$ is continuous on $(0,t)$ with values in $H$, and $\nrm{\Kop(t-s)s^az}\le C(t-s)^{(1-\theta)\beta-1}s^a\nrm{z}_{-\theta}$ is integrable, since $(1-\theta)\beta>0$ and $a>-1$. Hence, the integral exists in $H$, and by~\cite[Proposition~1.1.6]{ABHN11}, applied with the functional $\ip{\cdot}{\vphi_j}$, its coefficient with respect to $\vphi_j$ is $(k_{\lambda_j}*s^a)(t)z_j$. Since $s^a=\Gamma(a+1)g_{a+1}(s)$ and $g_\beta*g_{a+1}=g_{a+\beta+1}$ is finite on $(0,T]$, the series for $k_\lambda$ in \eqref{eq:app-series} can be convolved term by term with $s^a$, and $g_{(n+1)\beta}*g_{a+1}=g_{(n+1)\beta+a+1}$ gives
\begin{equation}\label{eq:app-ks}
k_\lambda*s^a=s_{a,\lambda}\qquad\text{on }(0,T],\quad\lambda\ge0 .
\end{equation}
Hence, the coefficients of both sides of the asserted identity coincide. For $a=0$ and $z\in H$, the substitution $s\mapsto t-s$ gives $\Sop_0(t)=\int_0^t\Kop(s)\ds$. By \eqref{eq:app-series},
\[
e_\lambda(t)-1=\sum_{n\ge1}(-\lambda)^ng_{n\beta+1}(t)=-\lambda\,s_{0,\lambda}(t),\qquad \lambda\ge0,
\]
which is the identity $\Eop(t)v-v=-\Sop_0(t)Av$ coefficient by coefficient; in particular, $A\Sop_0(t)=I-\Eop(t)$ on $H$. The case $\lambda=c$ gives $c\,s_{0,c}(t)=1-E_{\beta,1}(-ct^\beta)$, and $s_{a,c}=k_c*s^a$ is \eqref{eq:app-ks} with $\lambda=c$.

\emph{Part \ref{lem:operators:e}.} Write $\psi=\psi_1+\psi_2$ with $\psi_1\in\Leb^\infty(0,T;H)$ and $\psi_2\in\cIX{\DA{-\theta}}$. The function $t\mapsto\Eop(t)v$ is continuous by \ref{lem:operators:a}.

To show that $\Kop*\psi_1$ is continuous, we prove a H\"older estimate. Let $\phi\in\Leb^\infty(0,T;H)$ and $0\le t<t+\delta\le T$. Then
\[
(\Kop*\phi)(t+\delta)-(\Kop*\phi)(t)=\int_0^t\big(\Kop(t+\delta-s)-\Kop(t-s)\big)\phi(s)\ds+\int_t^{t+\delta}\Kop(t+\delta-s)\phi(s)\ds .
\]
With $r:=t-s$ in the first integral and $r:=t+\delta-s$ in the second, we obtain
\[
\nrm{(\Kop*\phi)(t+\delta)-(\Kop*\phi)(t)}\le\nrm{\phi}_{\Leb^\infty}\Big(\int_0^t\nrm{\Kop(r+\delta)-\Kop(r)}_{\L(H)}\dr+\int_0^\delta\nrm{\Kop(r)}_{\L(H)}\dr\Big).
\]
By \ref{lem:operators:a}, $\nrm{\Kop(r)}_{\L(H)}\le g_\beta(r)$, so that the second integral is at most $\int_0^\delta g_\beta(r)\dr=g_{1+\beta}(\delta)$. In the first integral, we split at $r=\delta$. For $0<r\le\delta$, we use $\nrm{\Kop(r+\delta)-\Kop(r)}_{\L(H)}\le g_\beta(r+\delta)+g_\beta(r)\le2g_\beta(r)$, since $g_\beta$ is decreasing. For $r>\delta$, we use that $\Kop$ is continuously differentiable on $(0,T]$ in $\L(H)$ with $\nrm{\Kop^{\prime}(\sigma)}_{\L(H)}\le C\sigma^{\beta-2}$, see \ref{lem:operators:b} with $\theta=0$; hence
\[
\nrm{\Kop(r+\delta)-\Kop(r)}_{\L(H)}=\Big\|\int_r^{r+\delta}\Kop^{\prime}(\sigma)\,\mathrm d\sigma\Big\|_{\L(H)}\le C\delta r^{\beta-2}.
\]
Consequently,
\[
\int_0^t\nrm{\Kop(r+\delta)-\Kop(r)}_{\L(H)}\dr\le2\int_0^\delta g_\beta(r)\dr+C\delta\int_\delta^\infty r^{\beta-2}\dr=2g_{1+\beta}(\delta)+\frac{C}{1-\beta}\,\delta^\beta,
\]
and since $g_{1+\beta}(\delta)=\delta^\beta/\Gamma(1+\beta)$, altogether
\begin{equation}\label{eq:K-hoelder}
\nrm{(\Kop*\phi)(t+\delta)-(\Kop*\phi)(t)}\le C\nrm{\phi}_{\Leb^\infty}\,\delta^\beta,\qquad 0\le t<t+\delta\le T,
\end{equation}
with $C$ depending only on $\beta$ and $T$. In particular, $\Kop*\psi_1\in\cIX{H}$.

For $\Kop*\psi_2$, we write $(\Kop*\psi_2)(t)=\int_0^T\chi_{(0,t)}(r)\Kop(r)\psi_2(t-r)\dr$, where $\chi_{(0,t)}$ is the indicator function of $(0,t)$. If $t_n\to t$ in $\I$, the integrands converge in $H$ for every $r\in(0,T)$ with $r\ne t$, since $\psi_2$ is continuous with values in $\DA{-\theta}$ and $\Kop(r)\in\L(\DA{-\theta},H)$. By \ref{lem:operators:b}, they are bounded by $Cr^{(1-\theta)\beta-1}\max_{s\in\I}\nrm{\psi_2(s)}_{-\theta}$, which is integrable since $\theta<1$, and dominated convergence gives the continuity of $\Kop*\psi_2$. Hence, $y\in\cIX{H}$.

For the scalar equation, fix $j$ and write $\lambda:=\lambda_j$, $e:=e_\lambda$ and $k:=k_\lambda$. As in the proof of \ref{lem:operators:d}, $y_j=v_j\,e+k*\psi_j$, where $\psi_j\in\Leb^\infty(0,T)$. Since $g_\beta*g_{1-\beta}=1$, the series for $k$ in \eqref{eq:app-series} can be convolved term by term with $g_{1-\beta}$, and $g_{1-\beta}*g_{(n+1)\beta}=g_{n\beta+1}$ gives $g_{1-\beta}*k=e$. Moreover, $s_{0,\lambda}=1*k$ by \eqref{eq:app-ks} with $a=0$, so that $e=1-\lambda\,(1*k)$ by the proof of \ref{lem:operators:d}. Hence,
\[
g_{1-\beta}*(e-1)=-\lambda\,1*(g_{1-\beta}*k)=-\lambda\,(1*e),\qquad e*\psi_j=1*\psi_j-\lambda\,1*(k*\psi_j),
\]
and therefore
\[
g_{1-\beta}*(y_j-v_j)=v_j\,g_{1-\beta}*(e-1)+(g_{1-\beta}*k)*\psi_j=-\lambda v_j\,(1*e)+e*\psi_j=1*\big(\psi_j-\lambda y_j\big).
\]
Since $\psi_j-\lambda y_j\in\Leb^1(0,T)$, this shows that $g_{1-\beta}*(y_j-v_j)\in\Wi^{1,1}(0,T)$, that it vanishes at $t=0$, and that $\pdt\big[g_{1-\beta}*(y_j-v_j)\big]+\lambda_jy_j=\psi_j$ a.e.\ in $(0,T)$; see also~\cite{Pod99,KRY20,Jin21} for this variation-of-constants formula.
\end{proof}

The following standard uniqueness result for scalar fractional equations is used repeatedly.

\begin{lemma}\label{lem:scalar-uniqueness}
Let $\lambda\ge0$ and $y\in\Leb^1(0,T)$ with $g_{1-\beta}*y\in\Wi^{1,1}(0,T)$, $(g_{1-\beta}*y)(0)=0$ and $\pdt(g_{1-\beta}*y)+\lambda y=0$ a.e.\ in $(0,T)$. Then $y=0$.
\end{lemma}

\begin{proof}
Since $g_{1-\beta}*y$ is absolutely continuous and vanishes at $t=0$, integrating the equation over $(0,t)$ gives $g_{1-\beta}*y=-\lambda\,(1*y)$. Let $Y:=1*y\in\Cont\I$. Convolution with $g_\beta$ and $g_\beta*g_{1-\beta}=1$ give
\[
Y=1*y=g_\beta*\big(g_{1-\beta}*y\big)=-\lambda\,g_\beta*Y .
\]
Hence, $\abs{Y}\le\lambda\,g_\beta*\abs{Y}$, and the Gronwall inequality for weakly singular kernels~\cite[Lemma~7.1.1]{He81} gives $Y=0$. Therefore, $y=Y^{\prime}=0$ a.e.\ in $(0,T)$.
\end{proof}

The derivatives of the convolutions with $\Kop$ in the proofs of \Cref{lem:response} and \Cref{thm:regularity} are justified by the following lemma.

\begin{lemma}\label{lem:K-convolution}
Let $\psi\in\Leb^1(0,T;H)$. Then $\Kop*(1*\psi)=\Sop_0*\psi=1*(\Kop*\psi)$, and $(\Sop_0*\psi)(t)\in D(A)$ for $t\in\I$. If, moreover, $\psi$ is essentially bounded on $(\eps,T)$ for every $\eps\in(0,T)$, then $\Kop*\psi\in\Cont((0,T];H)$, so that $\Sop_0*\psi\in\Wi^{1,1}(0,T;H)\cap\Cont^1((0,T];H)$ with $(\Sop_0*\psi)^{\prime}=\Kop*\psi$.
\end{lemma}

\begin{proof}
\emph{Identities.} By \Cref{lem:operators}~\ref{lem:operators:d}, $\Sop_0(\sigma)=\int_0^\sigma\Kop(r)\dr$ for $\sigma\in\I$. Let $t\in\I$. The norms of the integrands below are bounded by $g_\beta(t-s)\nrm{\psi(r)}$ and $g_\beta(s-r)\nrm{\psi(r)}$, which are integrable over ${\{0<r<s<t\}}$, so that Fubini's theorem gives
\begin{gather*}
\big(\Kop*(1*\psi)\big)(t)=\int_0^t\Kop(t-s)\int_0^s\psi(r)\dr\ds=\int_0^t\Big(\int_r^t\Kop(t-s)\ds\Big)\psi(r)\dr=\int_0^t\Sop_0(t-r)\psi(r)\dr,\\
\big(1*(\Kop*\psi)\big)(t)=\int_0^t\int_0^s\Kop(s-r)\psi(r)\dr\ds=\int_0^t\Big(\int_r^t\Kop(s-r)\ds\Big)\psi(r)\dr=\int_0^t\Sop_0(t-r)\psi(r)\dr .
\end{gather*}

\emph{Range.} By \Cref{lem:operators}~\ref{lem:operators:a} and \ref{lem:operators:d}, $\Sop_0(\sigma)$ maps $H$ into $D(A)$ and $A\Sop_0(\sigma)=I-\Eop(\sigma)$. Hence, $r\mapsto A\Sop_0(t-r)\psi(r)=\psi(r)-\Eop(t-r)\psi(r)$ is Bochner integrable on $(0,t)$, and since $A$ is closed, Hille's theorem~\cite[Proposition~1.1.7]{ABHN11} gives $(\Sop_0*\psi)(t)\in D(A)$.

\emph{Continuity on $(0,T]$.} Now let $\psi$ be as in the second assertion, let $\eps\in(0,T)$, and let $\phi:=\psi$ on $(\eps/2,T)$ and $\phi:=0$ on $(0,\eps/2)$, so that $\phi\in\Leb^\infty(0,T;H)$. For $t\in[\eps,T]$,
\[
(\Kop*\psi)(t)=\int_0^{\eps/2}\Kop(t-s)\psi(s)\ds+(\Kop*\phi)(t).
\]
The second term is continuous by the H\"older estimate \eqref{eq:K-hoelder} in the proof of \Cref{lem:operators}~\ref{lem:operators:e}. In the first term, $t-s\ge\eps/2$, so that $t\mapsto\Kop(t-s)$ is continuous on $[\eps,T]$ in $\L(H)$ by \Cref{lem:operators}~\ref{lem:operators:b}, and $\nrm{\Kop(t-s)\psi(s)}\le g_\beta(\eps/2)\nrm{\psi(s)}$; dominated convergence shows that this term is continuous on $[\eps,T]$. Since $\eps$ is arbitrary, $\Kop*\psi\in\Cont((0,T];H)$. Moreover, $\nrm{(\Kop*\psi)(t)}\le(g_\beta*\nrm{\psi})(t)$, and Young's inequality gives $\Kop*\psi\in\Leb^1(0,T;H)$.

\emph{Derivative.} Since $\Sop_0*\psi=1*(\Kop*\psi)$ and $\Kop*\psi\in\Leb^1(0,T;H)$, we have $\Sop_0*\psi\in\Wi^{1,1}(0,T;H)$ with $(\Sop_0*\psi)^{\prime}=\Kop*\psi$ a.e.\ in $(0,T)$. As $\Kop*\psi$ is continuous on $(0,T]$, the fundamental theorem of calculus shows that $\Sop_0*\psi\in\Cont^1((0,T];H)$ with this derivative.
\end{proof}

\section{Further proofs}\label{app:further}

\begin{proof}[Proof of \Cref{lem:singular-flux}]
We first note a property of $\Sop_a$, $a>-1$. Applying \ref{ML:derivative} successively with $a+\beta+1$ and $a+\beta$ in place of $\gamma$, we obtain
\[
s_{a,\lambda}^{\prime}(t)=\Gamma(a+1)\,t^{a+\beta-1}E_{\beta,a+\beta}(-\lambda t^\beta),\qquad s_{a,\lambda}^{\prime\prime}(t)=\Gamma(a+1)\,t^{a+\beta-2}E_{\beta,a+\beta-1}(-\lambda t^\beta),
\]
so that \ref{ML:decay} gives $\abs{s_{a,\lambda}^{\prime}(t)}\le Ct^{a+\beta-1}$ and $\abs{s_{a,\lambda}^{\prime\prime}(t)}\le Ct^{a+\beta-2}$ for all $\lambda\ge0$ and $t\in(0,T]$. As for $\Kop$ in the proof of \Cref{lem:operators}~\ref{lem:operators:b} with $\theta=0$, Taylor's formula shows that $\Sop_a$ is continuously differentiable on $(0,T]$ in $\L(H)$, with $\nrm{\Sop_a^{\prime}(t)}_{\L(H)}\le Ct^{a+\beta-1}$.

\emph{Mild solution.} By \eqref{eq:lift} and integration by parts, $A\ell_1=(\gamma_1/\meas{\domain})\,1+c\,\ell_1+\gfun_1$ in $V^*$, where $\dual{\gfun_1}{\vphi}:=-\scalk{g_1}{\vphi}{\partial\domain}$ for $\vphi\in V$. Let $y(t):=t^\gamma\ell_1$, with the coefficients $y_j(t)=t^\gamma\ell_{1,j}$, and let
\[
\psi(t):=c_\gamma t^{\gamma-\beta}\ell_1+t^\gamma A\ell_1=c_\gamma t^{\gamma-\beta}\ell_1+t^\gamma\Big(\frac{\gamma_1}{\meas{\domain}}\,1+c\,\ell_1+\gfun_1\Big).
\]
Since $\gamma\ge\beta$, we have $\psi\in\Leb^\infty(0,T;H)+\cIX{V^*}$. By \eqref{eq:powers}, $g_{1-\beta}*s^\gamma=\frac{\Gamma(\gamma+1)}{\Gamma(\gamma+2-\beta)}t^{\gamma+1-\beta}$, whose derivative is $c_\gamma t^{\gamma-\beta}$. Moreover, $\lambda_jy_j(t)=t^\gamma\dual{A\ell_1}{\vphi_j}$, since $A$ is symmetric. Hence, $g_{1-\beta}*y_j\in\Wi^{1,1}(0,T)$, $(g_{1-\beta}*y_j)(0)=0$ and
\[
\pdt\big(g_{1-\beta}*y_j\big)(t)+\lambda_jy_j(t)=c_\gamma t^{\gamma-\beta}\ell_{1,j}+t^\gamma\dual{A\ell_1}{\vphi_j}=\dual{\psi(t)}{\vphi_j},\qquad t\in(0,T).
\]
By \Cref{lem:operators}~\ref{lem:operators:e} with $\theta=1/2$ and $v=0$, the coefficients of $\Kop*\psi$ satisfy the same scalar problems, and \Cref{lem:scalar-uniqueness}, applied to the differences, gives $y=\Kop*\psi$.
By \Cref{lem:operators}~\ref{lem:operators:d},
\[
\Sop_\gamma(t)z_1-c_\gamma\Sop_{\gamma-\beta}(t)\ell_1=\Kop*\big[s^\gamma z_1-c_\gamma s^{\gamma-\beta}\ell_1\big](t).
\]
Adding these identities and using the definition of $z_1$, we obtain
\[
b_g(t)-b_{g_r}(t)=\Kop*\Big[s^\gamma\Big(\frac{f}{\fbar}\gamma_1+\gfun_1\Big)\Big](t).
\]
Together with \eqref{eq:response-mild} for $b_{g_r}$, this shows that $b_g$ satisfies \eqref{eq:response-mild} with $\gamma_g=\gamma_{g_r}+t^\gamma\gamma_1$ and $\gfun=\gfun_r+t^\gamma\gfun_1$, i.e.\ for the flux $g$.

\emph{Bounds.} The difference $d:=b_g-b_{g_r}=t^\gamma\ell_1+\Sop_\gamma(t)z_1-c_\gamma\Sop_{\gamma-\beta}(t)\ell_1$ is continuous on $\I$ with $d(0)=0$, since $\nrm{\Sop_\gamma(t)}_{\L(H)}\le Ct^{\gamma+\beta}$ and $\nrm{\Sop_{\gamma-\beta}(t)}_{\L(H)}\le Ct^\gamma$ by \Cref{lem:operators}~\ref{lem:operators:a}, and $d\in\Cont^1((0,T];H)$ by the differentiability of $\Sop_a$ shown above. By this bound for $\Sop_a^{\prime}$ with $a=\gamma$ and $a=\gamma-\beta$, and since $\gamma\ge\beta$,
\[
\nrm{d^{\prime}(t)}\le\gamma t^{\gamma-1}\nrm{\ell_1}+Ct^{\gamma+\beta-1}\nrm{z_1}+Cc_\gamma t^{\gamma-1}\nrm{\ell_1}\le Ct^{\beta-1};
\]
hence $\nrm{d(t)}\le\int_0^t\nrm{d^{\prime}(r)}\dr\le Ct^\beta$. Together with \Cref{lem:response} for $b_{g_r}$, this gives the regularity of $b_g$ and the first two bounds in \eqref{eq:response-bounds}. If $\gamma>\beta$, then $d(t)=\OO{t^\gamma}=\oo{t^\beta}$. If $\gamma=\beta$, then $c_\beta=\Gamma(1+\beta)$, $\Sop_\beta(t)z_1=\OO{t^{2\beta}}$, and $t^{-\beta}\big(t^\beta\ell_1-\Gamma(1+\beta)\Sop_0(t)\ell_1\big)\to0$, since $t^{-\beta}\Sop_0(t)\to I/\Gamma(1+\beta)$ strongly; hence again $d(t)=\oo{t^\beta}$, and the expansion of $S_g$ holds with $p_{g_r}(0)$. Moreover, $\ip{\ell_1}{1}=0$ and $\ip{z_1}{1}=\gamma_1-\gamma_1-c\ip{\ell_1}{1}=0$, so that \Cref{lem:operators}~\ref{lem:operators:c} gives $\ip{d(t)}{1}=0$, and hence $\ip{b_g(t)}{1}=0$. Finally, by \Cref{lem:operators}~\ref{lem:operators:a},
\[
b_g(t)-\ell(t)=b_{g_r}(t)-\ell_r(t)+\Sop_\gamma(t)z_1-c_\gamma\Sop_{\gamma-\beta}(t)\ell_1\in D(A),\qquad t>0.
\]

\emph{Consequences.} The proofs of \Cref{thm:regularity} and \Cref{cor:source-layer} use \Cref{ass:lift} only through the assertions of \Cref{lem:response}, through \eqref{eq:lift} at $t=0$, which gives \eqref{eq:G0-full}, and through the bound for $\gamma_g^{\prime}$ in the bound for $h^{\prime}$. Here \eqref{eq:lift} holds at $t=0$, since $\ell(0)=\ell_r(0)$ and $g(0)=g_r(0)$, so that \eqref{eq:G0-full} holds with $\mathfrak G_0=G_0+p_{g_r}(0)$. Moreover, $\abs{\gamma_g^{\prime}(t)}\le C(1+t^{\gamma-1})$, and $t^{\gamma-1}\le T^{\gamma-\beta}t^{\beta-1}$ since $\gamma\ge\beta$. Hence, the general bound for $h^{\prime}$ in \Cref{thm:regularity} is unchanged, whereas the bound for $F$ independent of $z$ becomes
\[
\abs{h^{\prime}(t)}\le C\bigl(t^{\rho-1}+t^{\gamma-1}+1\bigr).\qedhere
\]
\end{proof}

\begin{lemma}\label{lem:sine}
For $\beta\in(0,1)$, $\pi\beta(1-\beta)<\sin(\pi\beta)<\pi\beta$.
\end{lemma}

\begin{proof}
The upper bound is $\sin x<x$ for $x>0$. For the lower bound, let $\chi(\beta):=\sin(\pi\beta)-\pi\beta(1-\beta)$. Since $\chi$ is symmetric about $\beta=\frac12$, it suffices to consider $\beta\in(0,\frac12]$. Since $\chi(0)=\chi^{\prime}(0)=0$ and $\chi^{\prime\prime}(\beta)=\pi\big(2-\pi\sin(\pi\beta)\big)$, $\chi$ is strictly convex on $[0,\beta_*]$, where $\beta_*\in(0,\frac12)$ is given by $\sin(\pi\beta_*)=2/\pi$, and hence positive on $(0,\beta_*]$. On $[\beta_*,\frac12]$, $\chi$ is concave with $\chi(\beta_*)>0$ and $\chi(\frac12)=1-\frac\pi4>0$, and hence positive.
\end{proof}

\section*{Acknowledgements}
Karel Van Bockstal acknowledges the support of the Research Foundation – Flanders (FWO) through Senior Research Grant No. G083525N.
Nurbol Koshkarbayev acknowledges the support of the Methusalem Programme of Ghent University Special Research Fund (BOF) under Grant No. 01M01021, and the Science Committee of the Ministry of Science and Higher Education of the Republic of Kazakhstan under Grant No. BR31714735.

\noindent\textbf{Use of generative AI.} During the preparation of this manuscript, the authors used the generative AI tools Claude (Anthropic) and Microsoft Copilot to assist with manuscript revision and language editing, literature searches, the drafting of parts of the text and some proofs, and the development and checking of numerical code. The research questions, principal mathematical ideas and numerical methodology were developed by the authors. All AI-assisted arguments, computations, references and code included in the final manuscript were independently reviewed and verified by the authors, who take full responsibility for the content of the publication.

\bibliographystyle{unsrt}
\bibliography{isp_A_wellposedness}

\end{document}